\documentclass[12pt,a4paper,reqno]{amsart}
\usepackage{amssymb}
\usepackage[T1]{fontenc}
\usepackage[utf8]{inputenc}
\usepackage[english]{babel}
\usepackage{color}
\usepackage{hyperref}
\usepackage{srcltx}
\usepackage{enumerate}
\usepackage[hmargin=24mm,vmargin=20mm]{geometry}

\numberwithin{equation}{section}

\newtheorem{theorem}{Theorem}[section]
\newtheorem*{theoremprime}{Theorem~\ref{thm:main}$'$}
\newtheorem*{theoremPWprime}{Theorem~\ref{thm:PW}$'$}
\newtheorem{lemma}[theorem]{Lemma}
\newtheorem{proposition}[theorem]{Proposition}
\newtheorem{corollary}[theorem]{Corollary}
\theoremstyle{remark}
\newtheorem{remark}[theorem]{Remark}

\newcommand\T{\mathbb T}
\newcommand\R{\mathbb R}
\newcommand\Z{\mathbb Z}
\newcommand\C{\mathbb C}
\newcommand\V{\mathcal V}
\newcommand\mc{\mathcal C}
\newcommand\sign{\operatorname{sign}}

\newcommand\esssup{\operatorname*{ess\,sup}}

\newcommand\PW{\mathit{PW}}
\renewcommand\Re{\operatorname{Re}}

\newcommand\Cdot{{\mskip2mu\cdot\mskip2mu}}

\begin{document}

\title{Remez inequality in $L^{p}$}

\author{D.~V.~Gorbachev}
\address{D.\,V.~Gorbachev, Lomonosov Moscow State University, 119991 Moscow, Russia}
\email{dvgmail@mail.ru}

\author{S.~Yu.~Tikhonov}
\address{S.\,Yu.~Tikhonov, ICREA, Pg. Llu\'is Companys 23, 08010 Barcelona,
Spain; Centre de Recerca Matem\`atica, Campus de Bellaterra, Edifici C 08193
Bellaterra, Barcelona, Spain; Universitat Aut\'onoma de Barcelona, Spain}
\email{stikhonov@crm.cat}

\thanks{ST was supported by PID2023-150984NB-I00, 2021 SGR 00087, and the
CERCA Programme of the Generalitat de Catalunya and the Severo Ochoa and María de Maeztu
Program for Centres and Units of Excellence in R\&D (CEX2020-001084-M)}

\date{}

\begin{abstract}
For $0\le p\le\infty$ and $0<s<2\pi$, we study 
the sharp $L^p$ Remez constant for algebraic
polynomials of degree at most $N$ on the unit circle,
\[
\mathcal R_{N,p}^*(s)=\sup_{\substack{0\ne P\in\mathcal P_N\\ E\subset\mathbb T,\;|E|=s}}
\frac{\|P(e^{i\,\cdot\,})\|_{p,\mathbb T}}{\|P(e^{i\,\cdot\,})\|_{p,\mathbb T\setminus E}}.
\]
We prove that an arc of length $s$ is an extremal set, that is,
\[
\mathcal R_{N,p}^*(s)=\sup_{0\ne P\in\mathcal P_N}
\frac{\|P(e^{i\,\cdot\,})\|_{p,\mathbb T}}{\|P(e^{i\,\cdot\,})\|_{p,\mathbb T\setminus (-s/2,s/2)}}.
\]
For $0<p<\infty$, our proof extends the variational approach developed by
Abreu and Speckbacher for the equivalent $L^2$ concentration problem.
Combining it with the method of Kro\'o and Saff, we show that,
for $N\ge1$, the extremal pair is unique up to natural equivalence
and that the extremizer has $N$ simple zeros on the unit circle.
The case $p=0$ is solved explicitly. By passing to the limit
$p\to\infty$, we recover the optimality of arcs in the sharp $L^\infty$ Remez inequality. 
For fixed $N$, we also obtain asymptotics of the Remez constant
as $s\downarrow0$ and $s\uparrow2\pi$, uniformly in~$p$,
with coefficients determined by the classical Nikol'skii
and Chebyshev problems, respectively.
Finally, we announce
results for Paley--Wiener spaces and applications of Geronimus's method
to $L^1$ concentration.
\end{abstract}



\maketitle


\section{Introduction}

\subsection{Trigonometric polynomials}
Let $\T=\R/(2\pi\mathbb Z)$ be the circle of length $|\T|=2\pi$ equipped with Lebesgue
measure, and let $\mathcal P_N$ be the set of polynomials $P\in \mathbb{C}[z]$ of degree at
most $N\in \Z_+:=\{0,1,2,\ldots\}$. For a measurable subset $F$ of $\T$ or
$\R$ with positive finite measure, define the normalized functionals
\[
\|f\|_{p,F}= \begin{cases} \exp\bigl(|F|^{-1}\int_F\log|f|\,dt\bigr), & p=0,\\
\bigl(|F|^{-1}\int_F|f|^p\,dt\bigr)^{1/p}, & 0<p<\infty,\\ \esssup_{F}|f|, &
p=\infty.
\end{cases}
\]
We will also use $\|f\|_{L^p(F)}:=\bigl(\int_F|f|^p\,dt\bigr)^{1/p}$
for $0<p<\infty$ and
$\|f\|_{L^\infty(F)}:=\|f\|_{\infty,F}$.
The notation $A\sim B$ means $A/B\to1$.

For a measurable set $E\subset\T$ with measure
$|E|<2\pi$, set
\begin{equation}\label{R-E}
\mathcal R_{N,p}(E)= \sup_{0\ne P\in\mathcal P_N}
\frac{\|P(e^{i\Cdot})\|_{p,\T}} {\|P(e^{i\Cdot})\|_{p,\T\setminus E}},\quad 0\le
p\le\infty.
\end{equation}
The Remez problem, named after Evgeny Remez, asks for the maximum value of
\eqref{R-E} over all sets $E$ of prescribed measure
$s\in[0,2\pi)$, that is,
\begin{equation}\label{R-s}
\mathcal R_{N,p}^{*}(s):= \sup_{E\subset \T,\; |E|=s} \mathcal R_{N,p}(E).
\end{equation}
Note that if $N=0$, then $\mathcal R_{0,p}^{*}(s)=1$.

A pair $(P,E)$ attaining the suprema in~\eqref{R-E}
and~\eqref{R-s} is called an \emph{extremal pair}.
For $0<p<\infty$ and every $s\in[0,2\pi)$, such a pair exists
(see Lemma~\ref{lem:basic-concentration} for $N\ge1$).
Clearly, extremality is preserved under the transformation
\[
(P,E)\mapsto (cP(e^{-i\theta}\Cdot),E+\theta),
\quad 0\ne c\in\mathbb C,\quad \theta\in\T,
\]
as well as under modifications of $E$ on sets of measure zero.
Throughout the paper, we identify measurable sets up to sets of measure
zero and extremal pairs up to the above transformation.

Let $\mathcal V_N$ be the real vector space
\[
\mathcal V_N=\bigl\{q(t)=e^{-iNt/2}P(e^{it})\colon
P\in\mathcal P_N,\ \text{$q$ is real-valued on $\R$}\bigr\}.
\]
Note that $\dim\mathcal V_N=N+1$ and
$q(t+2\pi)=(-1)^Nq(t)$, so the moduli
and products of any two elements of $\V_N$ are $2\pi$-periodic.
If $q(t)=ce^{-iNt/2}P(e^{it})$ belongs to $\V_N$ for some
constant $c$ of modulus one, we call~$q$ a \emph{real representative}
of $P$.
Such a representative exists whenever $P\in\mathcal P_N$ has
$N$ zeros on the unit circle, counted with multiplicities.

In what follows, unless otherwise stated, we take the arc centered at zero:
\[
I_s:=(-s/2,s/2)\subset\T.
\]
We can now state our main result.
\begin{theorem}\label{thm:main}
Let $N\ge1$, $0<p<\infty$, and $0<s<2\pi$.

\begin{enumerate}[\rm (i)]
\item We have
\begin{equation}\label{eq:main}
\mathcal R_{N,p}^{*}(s)=\mathcal R_{N,p}(I_s).
\end{equation}

\item The extremal pair $(P,I_s)$ is unique. The polynomial $P$ has $N$ simple
zeros of the form $e^{i\theta}$ with $\theta\in\T\setminus\overline{I_s}$
and there exists $c>0$ such that
\begin{equation}\label{P-P}
|P(e^{it})|>c,\quad t\in I_s,\quad
|P(e^{it})|\le c,\quad t\in\T\setminus I_s.
\end{equation}
Moreover, the real representative of $P$ is even.
\end{enumerate}
\end{theorem}

To state the Remez estimate for $p=0$, 
let
\[
\ell(\tau)=\frac4\tau\int_0^{\tau/4}\log(2\sin x)\,dx,
\quad 0<\tau<2\pi,
\]
and let $\mathrm T_N$ denote the Chebyshev polynomial defined by
$\mathrm T_N(\cos\theta)=\cos N\theta$.

\begin{proposition}\label{prop:add-L0}
For $N\ge1$ and $0<s<2\pi$,
\begin{equation}\label{eq:add-L0}
\mathcal R_{N,0}^{*}(s)= \exp\bigl(-N\ell(2\pi-s)\bigr).
\end{equation}
The unique extremal pair is given by $((z+1)^N,I_s)$.
\end{proposition}

Note that for $N\ge2$, in contrast to the case $0<p<\infty$
(see Theorem~\ref{thm:main}), all zeros of the extremal polynomial
for $p=0$ coincide.

In the case $p=\infty$, the following result was proved by Tikhonov and Yuditskii~\cite{TY}.

\begin{proposition}\label{prop:TY}
Let $N\ge1$ and $0<s<2\pi$. Then
\begin{equation*}
\mathcal R_{N,\infty}^{*}(s)= \mathrm T_N(\sec(s/4))
\end{equation*}
and the unique extremal pair is $(P,I_s)$ with real representative
\begin{equation}\label{P-T}
q(t)=\mathrm T_N(\sec(s/4)\cos(t/2)).
\end{equation}
\end{proposition}

In Subsection~\ref{sec:infty}, we give an alternative proof of the optimality of $I_s$ in the maximum norm
based on Theorem~\ref{thm:main}.
The proof in~\cite{TY} uses conformal mappings onto periodic
comb domains and differs substantially from our variational approach.

Theorem~\ref{thm:main} as well as Propositions
\ref{prop:add-L0} and
\ref{prop:TY} can be also formulated for
 $\mathcal T_n$ and $\mathcal T_n^{\R}$, the spaces of complex and
real trigonometric polynomials of degree at most $n$, respectively.
Note that $\V_{2n}=\mathcal T_n^\R$.
Every $T\in\mathcal T_n$ can be written as
$T(t)=e^{-int}P(e^{it})$, $P\in\mathcal P_{2n}$, and conversely.

\begin{corollary}
Let $n\ge1$, $0<s<2\pi$, and $0\le p\le\infty$. Then
\[
\sup_{\substack{0\ne T\in \mathcal T_n\\ E\subset\T,\;|E|=s}}
\frac{\|T\|_{p,\T}}{\|T\|_{p,\T\setminus E}}= \sup_{0\ne T\in \mathcal T_n}
\frac{\|T\|_{p,\T}}{\|T\|_{p,\T\setminus I_s}} =\mathcal R_{2n,p}^{*}(s)
\]
and the same holds for $\mathcal T_n^{\R}$.
In both spaces, the extremal pair $(T,I_s)$ is unique, and $T$ is even.
For $0<p\le\infty$, $T$ has $2n$ simple zeros in
$\T\setminus\overline{I_s}$, while for $p=0$ it has a single
zero of multiplicity $2n$ at $t=\pi$.
Moreover, $T$ can be chosen real-valued so that, for some $c>0$,
$T(t)>c$ on $I_s$ and $|T(t)|\le c$ on $\T\setminus I_s$.
\end{corollary}

\subsubsection{The concentration problem}

For $0<p<\infty$, we also consider the $L^p$ concentration
problem
\begin{equation}\label{Cstar}
\mc_{N,p}^{*}(s):= \sup_{E\subset\T,\;|E|=s}\mc_{N,p}(E),
\quad s\in[0,2\pi],
\end{equation}
where
\begin{equation}\label{C-E}
\mc_{N,p}(E):= \sup_{0\ne P\in\mathcal P_N} \Lambda_p(P(e^{i\Cdot}),E),\quad
\Lambda_p(f,E):= \frac{\int_E|f(t)|^p\,dt}{\int_\T|f(t)|^p\,dt}.
\end{equation}
If $N=0$, then $\mc_{0,p}^{*}(s)=s/(2\pi)$.

For $0<p<\infty$ and $s\in[0,2\pi)$, the $L^p$ concentration problem
\eqref{Cstar} is equivalent to the Remez problem since
\begin{equation}\label{R-C-N}
\mathcal R_{N,p}^{*}(s)= \Bigl(\frac{1-s/(2\pi)}
{1-\mc_{N,p}^{*}(s)}\Bigr)^{1/p}.
\end{equation}
Moreover, the extremal pairs for the two problems coincide.
Thus, Theorem~\ref{thm:main} can be reformulated 
as follows.

\begin{theoremprime}
Under the assumptions of Theorem~\ref{thm:main}, we have
\begin{equation}\label{eq:main-concentration}
\mc_{N,p}^{*}(s)=\mc_{N,p}(I_s).
\end{equation}
The extremal pair $(P,I_s)$ is unique, and $P$ has the
properties stated in Theorem~\ref{thm:main}(ii).

Moreover, the function $C(s):=\mc_{N,p}^{*}(s)$ is smooth and satisfies
$C'(s)>0$ and $C''(s)<0$ for $0<s<2\pi$.
\end{theoremprime}

Theorem~\ref{thm:main}$'$
is slightly stronger than Theorem~\ref{thm:main}, so we will prove only the former.

For $p=2$, equality in~\eqref{eq:main-concentration} was proved by
Abreu and Speckbacher~\cite{AS}. Our approach builds on their idea:
group the zeros of an extremal polynomial according to the components
of a sublevel set and translate these groups.
We translate one group of zeros together with the
corresponding component of the sublevel set.\footnote{The idea of translating a component of a sublevel set
together with the zeros it contains already appears in P\'olya's
work on algebraic polynomials (see Aigner and
Ziegler~\cite[pp.~165--166]{AZ}).
A related idea was used by
Erd\'elyi~\cite[proof of Proposition~3]{Erdelyi-Remez}
in the $L^\infty$ Remez problem for even trigonometric polynomials.} The resulting variation
keeps the measure of the set fixed
automatically. This makes the proof considerably simpler.\footnote
{We arrived at this modification independently of Abreu
and Speckbacher, who use the same variation in a recent
revision of their paper, where they extend their approach
to a class of de Branges spaces.}
We compute the second derivative of the denominator as a mixed
derivative, so that each factor is differentiated only once.
The first variation turns the second variation into integrals of total
derivatives, and their signs follow from the monotonicity of
logarithmic derivatives. As a result, the argument works for every
$0<p<\infty$. Moreover, by an averaging argument, we show that
every extremal polynomial, not just some particular extremizer,
has all its $N$ zeros on the unit circle.

\subsubsection{Historical remarks}
The classical Remez problem for real algebraic
polynomials on $[-1,1]$ goes back to~\cite{Remez}, where
the analogue of \eqref{R-s} was solved for $p=\infty$;
see also~\cite{boyanov}.

Remez-type inequalities for polynomials on the circle were also studied by
Stechkin and Ul'yanov~\cite[Ch.~I, \S~2]{StechkinUlyanov}. In our notation, they
obtained the estimate
\[
\mathcal R_{N,\infty}^{*}(s)\le (N+1)\Bigl(\sin\frac{2\pi-s}{8N}\Bigr)^{-N},
\quad N\ge1,\quad 0<s<2\pi.
\]
It gives the correct power order as $s\uparrow2\pi$, but not the sharp
constant.
Further, Erd\'elyi, M\'at\'e, and Nevai~\cite{EMN}
(see also~\cite[Theorem~4.6]{Erdelyi93}) obtained, for each $0<p<\infty$,
the estimate
\[
\mathcal R_{2n,p}^{*}(s)\le \Bigl(\Bigl(1-\frac{s}{2\pi}\Bigr)
\bigl(1+e^{4pns}\bigr)\Bigr)^{1/p}, \quad 0<s\le\frac14.
\]
In particular, $\mathcal R_{2n,p}^{*}(1/n)\asymp_p1$ as $n\to\infty$. 
For $p=\infty$, 
Erd\'elyi~\cite{Erdelyi-Remez} showed that, for small $s$, 
$\mathcal R_{2n,\infty}^{*}(s)\lesssim e^{cns}$.
Further estimates were obtained by
 Ganzburg~\cite{Ganzburg-Remez},
 Nazarov~\cite{Nazarov}, Erd\'elyi~\cite{Erdelyi} and many others.
The sharp estimate and its extremizers were found by Tikhonov and Yuditskii~\cite{TY}.

Benyamini, Kro\'o, and Pinkus~\cite{BKP} studied the following
$L^1$ half-concentration problem in a general setting. Let $\mu$ be
a nonatomic measure and let $M$ be a subspace of $L^1(X,\mu)$.
The quantity $\alpha^*(M)$ measures how well $M$ resists concentration:
it is the largest $\alpha$ such that no function in $M$ puts more than
half of its $L^1$ norm on a set of measure at most $\alpha$,~i.e.,
\[
\alpha^*(M)=\sup\biggl\{\alpha>0\colon \sup_{0\ne f\in M}\,
\sup_{\mu(E)\le\alpha}\frac{\int_E |f|\,d\mu}{\int_X |f|\,d\mu}\le\frac12\biggr\}.
\]
Consequently, if $f$ is supported on a set of measure at most $\alpha^*(M)$,
then $0$ is a best $L^1$-approximation to $f$ from $M$.
They obtained general lower bounds for $\alpha^*(M)$ using Nikol'skii inequalities
and upper bounds for weak Chebyshev systems using the Hobby--Rice theorem,
in particular, $\alpha^*(\mathcal T_n^{\R})\le \pi/(n+1)$ for $n\ge0$.
By the monotonicity of $\mc_{2n,1}^{*}$, we have
$\alpha^*(\mathcal T_n^{\R})=(\mc_{2n,1}^{*})^{-1}(1/2)$.

For all sufficiently large~$n$, Malykhin and Ryutin~\cite{MR} proved that
\begin{equation}\label{C-R-L1}
\mc_{2n,1}^{*}(s_n)=\frac12,\quad s_n:=\frac{\pi}{n+1},
\end{equation}
and hence $\alpha^*(\mathcal T_n^{\R})=s_n$.
An extremal pair consists of the arc $I_{s_n}$
and the Rogosinski polynomial
$\cos((n+1)t)/(\cos t-\cos(s_n/2))$.\footnote{Recently, Areshidze~\cite{Areshidze} proved~\eqref{C-R-L1} for all $n\ge1$
and established the optimality of arcs for every concentration
level $1/k$, $k>1$.}
Note that, to analyze the lengths and positions of the components
of $E$ for an extremal pair $(T,E)$, the authors used
the orthogonality condition
$(2\mathbf1_E-1)\sign T\perp\mathcal T_n^{\R}$
and a bound for the $(L^1,L^\infty)$ Nikol'skii constant.

\subsection{Asymptotic results}
It turns out that, for
 fixed $N$ and
$s\downarrow0$ or $s\uparrow2\pi$,
the asymptotics of the Remez constants are closely related
to the following two classical problems in approximation theory:
the Nikol'skii problem
(sometimes also called the point evaluation problem),
\begin{equation*}
\mathcal N_{N,p}:= \sup_{0\ne P\in\mathcal P_N}
\frac{\|P(e^{i\Cdot})\|_{\infty,\T}}{\|P(e^{i\Cdot})\|_{p,\T}},\quad 0\le p\le\infty,
\end{equation*}
and the Chebyshev problem of a monic polynomial of minimal norm,
\[
m_{N,p}:= \min_{P(x)=x^N+\ldots\in\mathcal P_N} \|P\|_{p,[-1,1]}, \quad 0\le
p\le\infty.
\]
For $0<p<\infty$, set
\begin{equation}\label{eq:Bp}
B_p=\frac{1}{2\pi}\int_0^{2\pi}|2\cos t|^p\,dt
=\frac{\Gamma(p+1)}{\Gamma(p/2+1)^2}
\end{equation}
and
\begin{equation}\label{a-b-def}
a_{N,p}= \frac{\mathcal N_{N,p}^{p}-1}{2\pi p},\quad
b_{N,p}=\frac{2^N B_{Np}^{1/p}}{m_{N,p}}.
\end{equation}
In the endpoint cases $p=0,\,\infty$, the coefficients $a_{N,p}$ and $b_{N,p}$
are defined by continuity (see Section~\ref{sec-classic}).

We obtain the following surprising result.

\begin{theorem}\label{thm:R-asymp}
For every $N\ge1$, uniformly over $0\le p\le\infty$,
\[
\mathcal R_{N,p}^{*}(s)= \begin{cases}
1+a_{N,p}s+O_N(s^2), & s\downarrow0,\\
b_{N,p}(2\pi-s)^{-N}(1+o_N(1)), & s\uparrow2\pi.
\end{cases}
\]
\end{theorem}

Apart from the trivial case $p=\infty$, the Nikol'skii problem
has explicit solutions for $p=0,\,2$
(see the proof of Proposition~\ref{prop:R-small-uniform}, 
see also~\cite{Ger38} for 
 $p=1$).
For the Chebyshev problem, exact solutions
are known for $p=0,\,1,\,2,\,\infty$
(see the proof of Proposition~\ref{prop:R-near-full}).
For other values of $p$, general explicit
formulas are not known for either problem. Thus, even the leading
terms of these asymptotics are expressed
in terms of nontrivial extremal problems.

\subsection{Organization of the paper}
Section~\ref{sec:prelim} is devoted to the proof of Theorem~\ref{thm:main}$'$.
We establish the location of the zeros and prove the optimality of arcs
by a one-parameter variation. We then prove simplicity of the zeros,
uniqueness of the extremal pair, and strict concavity of the concentration
function. We conclude the section with the endpoint cases $p=0,\,\infty$
and continuity of the Remez constants in~$p$.
Section~\ref{sec-classic} establishes the asymptotics of the Remez
constants and their connections with the Nikol'skii and Chebyshev problems.
In Section~\ref{sec:final-remarks}, we announce results for bandlimited
functions and applications of Geronimus's method to $L^1$ concentration.

\section{Proof of Theorem~\ref{thm:main} and endpoint cases}
\label{sec:prelim}

Throughout this section, unless otherwise stated, we assume
$N\ge1$ and $0<p<\infty$. As usual, 
for a real-valued function~$f$ on $\T$,
a sublevel set of $f$ is 
$\{t\in\T\colon f(t)\le c\}.
$

\subsection{General properties of concentration}
\begin{lemma}\label{lem:basic-concentration}
For every $s\in[0,2\pi]$, the supremum in~\eqref{Cstar} is attained.
For a fixed measurable $E\subset\T$, the supremum in~\eqref{C-E} is also attained.
If $0<s<2\pi$ and $(P,E)$ is an extremal pair, then $|P(e^{it})|$ is nonconstant
and, for some $c>0$, we have
\begin{equation}\label{eq:upper-level}
E=\{|P(e^{i\Cdot})|>c\}.
\end{equation}
For fixed extremal $P$, this set is unique.
\end{lemma}

\begin{proof}
Similar existence results for $p=2$ are contained in Lemmas~2.3 and~2.4
of~\cite{AS}. Our proof also yields the uniqueness of the extremal set.

By homogeneity, we have
\[
\mc_{N,p}^{*}(s)= \sup_{P\in \mathcal B} \Phi(P),\quad \mathcal B:=
\biggl\{P\in\mathcal P_N\colon \int_\T|P(e^{it})|^p\,dt=1\biggr\},
\]
where
\begin{equation}\label{Phi-def}
\Phi(P):= \sup_{\substack{E\subset\T,\; |E|=s}} \int_E|P(e^{it})|^p\,dt.
\end{equation}
For $s=0$ and $s=2\pi$ the supremum is clearly attained, so from now on we assume that $0<s<2\pi$.

To find a maximizing set in~\eqref{Phi-def}, we use
the bathtub principle~\cite[Theorem~1.14]{LL}.
Fix $P\in\mathcal P_N$. If $|P(e^{it})|$ is nonconstant, its
level sets are finite, since $|P(e^{it})|^2$
is a trigonometric polynomial.
Hence there exists $c>0$ such that
\[
E_0=\{|P(e^{i\Cdot})|>c\},\quad |E_0|=s.
\]
For any measurable set $E\subset\T$ with $|E|=s$, we have
\[
\int_{E_0}|P(e^{it})|^p\,dt-\int_E|P(e^{it})|^p\,dt
=\int_\T(\mathbf1_{E_0}-\mathbf1_E)(|P(e^{it})|^p-c^p)\,dt\ge0.
\]
Since the level set $\{|P(e^{i\Cdot})|=c\}$ has measure zero,
equality holds only if $E=E_0$.
Thus the supremum in~\eqref{Phi-def} is attained uniquely on $E_0$.
If $|P(e^{it})|$ is constant, the supremum in~\eqref{Phi-def} is attained on
any set of measure $s$.

The functional $P\mapsto\Phi(P)$ is continuous, since
\[
|\Phi(P)-\Phi(Q)|\le
\int_\T\bigl||P(e^{it})|^p-|Q(e^{it})|^p\bigr|\,dt.
\]
Moreover, $\mathcal B$ is compact by finite dimensionality of $\mathcal P_N$.
Choosing $P_0\in\mathcal B$ maximizing $\Phi$ and a maximizing set $E_0$
for this polynomial, we obtain an extremal pair $(P_0,E_0)$.
The same compactness yields attainment of the supremum
in~\eqref{C-E} for fixed $E$.

Now let $(P,E)$ be an extremal pair. For $Q(z)=1+z$, we have
\begin{equation*}
\Lambda_p(Q(e^{i\Cdot}),I_s)=
\frac{\int_0^{s/2}\cos^p(t/2)\,dt}
{\int_0^\pi\cos^p(t/2)\,dt}>\frac{s}{2\pi},
\end{equation*}
since $\cos^p(t/2)$ is strictly decreasing on $[0,\pi]$.
Hence $|P(e^{i\Cdot})|$ is nonconstant; otherwise,
$\Lambda_p(P(e^{i\Cdot}),E)=s/(2\pi)$. Thus we obtain
\eqref{eq:upper-level} and uniqueness of $E$ for fixed~$P$.
\end{proof}

By extending an extremal set for $s'$ and restricting one for $s''$,
we obtain, using Nikol'skii's inequality,
\[
0<\mc_{N,p}^{*}(s'')-\mc_{N,p}^{*}(s')
\le \frac{\mathcal N_{N,p}^{p}}{2\pi}\,(s''-s'),
\quad 0\le s'<s''\le2\pi.
\]
Thus, $\mc_{N,p}^{*}$ is Lipschitz continuous and strictly increasing
on $[0,2\pi]$ from $0$ to $1$.

\subsection{Location of zeros of extremal polynomials}

From now on, we assume $0<s<2\pi$.
As in~\cite{AS}, it is convenient to work with the complement
$F=\T\setminus E$ of a set $E$ with $|E|=s$. We set
\[
\tau=2\pi-s,\quad \lambda=1-\mc_{N,p}^{*}(s).
\]
Clearly, $0<\lambda<1$. It follows from the definition of $\mc_{N,p}^{*}(s)$ that
for every $P\in\mathcal P_N$ and every measurable set
$F\subset\T$ with $|F|=\tau$,
\begin{equation}\label{eq:extremality}
\int_\T(\mathbf1_F-\lambda)|P(e^{it})|^p\,dt\ge0,
\end{equation}
with equality for $P\ne0$ if and only if $(P,\T\setminus F)$
is an extremal pair.

For $p=2$, Lemma~3.2 of~\cite{AS} establishes the location of zeros for a
selected extremizer. We prove the corresponding assertion for every extremizer
and all $p>0$.

\begin{proposition}\label{prop:saturation}
Every extremal polynomial for $0<s<2\pi$ has degree $N$, and all its zeros
lie on the unit circle.
\end{proposition}

\begin{proof}
Let $(P,E)$ be an extremal pair and $F=\T\setminus E$. By
Lemma~\ref{lem:basic-concentration}, we may take $F=\{|P(e^{i\Cdot})|\le c\}$,
where $c>0$. In light of~\eqref{eq:extremality}, $\Lambda_p(P(e^{i\Cdot}),F)=\lambda$.

Suppose that $\deg P<N$ or that $P$ has a zero off the unit circle.
Let $\phi\in[0,2\pi)$.
If $\deg P<N$, put $B(z)=z$ and $P_\phi(z)=P(z)(1+e^{i\phi}z)$.
If $\deg P=N$, write $P(z)=(z-a)Q(z)$ with $|a|\ne1$ and put
\[
B(z)=\frac{1-\overline a z}{z-a},\quad
P_\phi(z)=Q(z)\bigl(z-a+e^{i\phi}(1-\overline a z)\bigr).
\]
In both cases, $B$ is nonconstant and $|B(z)|=1$ on the unit circle.
Hence $0\ne P_\phi\in\mathcal P_N$ and, for $|z|=1$,
\begin{equation*}
|P_\phi(z)|^p=|P(z)|^p|1+e^{i\phi}B(z)|^p.
\end{equation*}
Since $|B(z)|=1$, we have
\begin{equation}\label{eq:averaging-density}
\int_\T|P_\phi(z)|^p\,d\phi
=|P(z)|^p\int_\T|1+e^{i\phi}|^p\,d\phi.
\end{equation}
It follows from~\eqref{eq:extremality} that
\[
J(\phi)=\int_\T(\mathbf1_F-\lambda)|P_\phi(e^{it})|^p\,dt\ge0.
\]
By~\eqref{eq:averaging-density} and the extremality of $(P,E)$,
we have $\int_\T J(\phi)\,d\phi=0$.
Since $J$ is continuous and nonnegative, $J(\phi)=0$ for all
$\phi$. Thus, every pair $(P_\phi,E)$ is extremal.

Fix $t\in E$ and choose $\phi$ such that
$e^{i\phi}=-1/B(e^{it})$. Then $P_\phi(e^{it})=0$,
which contradicts the continuity of $P_\phi$ and
\eqref{eq:upper-level} applied to $(P_\phi,E)$.
Thus $\deg P=N$ and every zero lies on the unit circle.
\end{proof}

\begin{remark}[Historical notes]
Erd\'elyi~\cite[Proposition~1]{Erdelyi-Remez} proved that
every extremizer in the $L^\infty$ Remez problem of maximizing
$|T(0)|$ over even $T\in\mathcal T_n^\R$ has only real zeros.
A nonreal zero allows him to increase $|T(0)|$ while preserving
admissibility.
An argument closer to ours is due to Konyagin.
In the $L^1$ concentration problem, it follows from the proof
of Konyagin's lemma (see~\cite[Lemma~2]{MR}) that every
extremizer $T\in\mathcal T_n^\R$ has exactly $2n$ zeros
on $\T$, counted with multiplicities. Konyagin varies a positive
factor and uses the linearity of the resulting increment of
the $L^1$-norm to obtain a family of extremizers. Their moduli
cannot all be constant on the boundary of the extremal set.
The same argument is used in~\cite[Lemma~2.2]{Areshidze}.
Neither argument extends directly to complex algebraic
polynomials on the unit circle for arbitrary $0<p<\infty$.
\end{remark}

Fix an extremal pair $(P,E)$. By Proposition~\ref{prop:saturation},
\[
P(z)=A\prod_{\nu=1}^N(z-e^{i\theta_\nu}),\quad A\ne0.
\]
Substituting $z=e^{it}$ and multiplying by $e^{-iNt/2}$, we find
that a real representative of $P$ has the form
\begin{equation}\label{eq:root-product}
q(t)=C\prod_{\nu=1}^{N}2\sin\frac{t-\theta_\nu}{2},\quad
0\ne C\in\R,
\end{equation}
where the zeros $0\le \theta_{1}\le \ldots\le \theta_{N}<2\pi$ are listed with multiplicities.
By Lemma~\ref{lem:basic-concentration}, we may replace $F$ by its closed representative $\{|q|\le c\}$, i.e., 
\begin{equation}\label{q-F}
F=\T\setminus E=\{|q|\le c\},\quad c>0,\quad |F|=\tau.
\end{equation}
For every $\tilde q\in\V_N$ and every measurable set $\tilde F\subset\T$ with $|\tilde F|=\tau$,
\eqref{eq:extremality} gives
\begin{equation}\label{eq:real-extremality}
\int_\T(\mathbf1_{\tilde F}-\lambda)|\tilde q|^p\,dt\ge0,
\end{equation}
with equality for $(\tilde q,\tilde F)=(q,F)$.

\subsection{Grouping of zeros}

We denote a closed arc on $\T$ with endpoints $a$ and $b$ by $[a,b]$.

\begin{proposition}\label{prop:geometry}
After a rotation, the set $F$ in~\eqref{q-F} can be represented as
\begin{equation}\label{a-b}
F=\bigcup_{j=1}^{K}\,[a_j,b_j],\quad 1\le K\le N,\quad
0<a_1<b_1<\ldots<a_K<b_K<2\pi.
\end{equation}
All zeros of $q$ lie strictly inside $F$, and each arc contains at least one
distinct zero. The endpoints satisfy
\begin{equation}\label{eq:boundary-values}
|q(a_j)|=|q(b_j)|=c,\quad j=1,\ldots,K.
\end{equation}
\end{proposition}

\begin{proof}
Away from the zeros, \eqref{eq:root-product} implies
\begin{equation}\label{eq:log-concave}
(\log|q|)'(t)=\frac12\sum_{\nu=1}^{N}
\cot\frac{t-\theta_\nu}{2},\quad
(\log|q|)''(t)=-\frac14\sum_{\nu=1}^{N}
\csc^2\frac{t-\theta_\nu}{2}<0.
\end{equation}
Let $0\le \vartheta_1<\ldots<\vartheta_m<2\pi$ be the distinct zeros of $q$
on $\T$, with $\vartheta_{m+1}:=\vartheta_1+2\pi$.
On each interval $(\vartheta_j,\vartheta_{j+1})$, $j=1,\ldots,m$, the function
$\log|q|$ is strictly concave by~\eqref{eq:log-concave} and tends to $-\infty$ at
both endpoints. Thus $|q|$ first strictly increases and then strictly decreases.

Consequently, on each $(\vartheta_j,\vartheta_{j+1})$, the set $\{|q|\le c\}$
either consists of two parts adjacent to its endpoints or coincides with the
whole interval. Combining the parts adjacent to the same zero,
we obtain a finite union of disjoint closed arcs. Each component contains at least
one distinct zero, so $K\le m\le N$. Since $c>0$, all zeros lie
strictly inside~$F$, and by continuity $|q|=c$ at the endpoints of its components.

Finally, since $|F|=\tau<2\pi$, after a rotation we may assume that
$0$ lies outside $F$. Numbering the components in their order,
we obtain \eqref{a-b}.
\end{proof}

\subsection{Proof of $\mc_{N,p}^{*}(s)=\mc_{N,p}(I_s)$}\label{sec:algebra}

Suppose $K\ge2$ in~\eqref{a-b}. We use a simultaneous translation
of one group of zeros and the corresponding component of $F$. Put
\[
F_1=[a_1,b_1],\quad F_2=\bigcup_{j=2}^K\,[a_j,b_j],
\]
and
\[
q_j(t)=\prod_{\theta_\nu\in F_j}2\sin\frac{t-\theta_\nu}{2},\quad
A_j=\frac{q_j'}{q_j},\quad j=1,2,
\]
that is, $q=Cq_1q_2$.
For a real parameter $u$ close to zero, define
\[
q_u(t)=Cq_1(t-u)q_2(t),\quad F_u=(F_1+u)\cup F_2.
\]
Then $q_u\in\V_N$ and $|F_u|=|F|=\tau$ for sufficiently small $|u|$.
We need not require $F_u$ to be a sublevel set of $|q_u|$.
Set
\[
J(u)=\int_{F_u}|q_u|^p\,dt,\quad D(u)=\int_\T|q_u|^p\,dt,
\quad L(u)=J(u)-\lambda D(u).
\]
By~\eqref{eq:real-extremality},
\begin{equation}\label{eq:L-min}
L(u)\ge L(0)=0.
\end{equation}
We will show that $L''(0)<0$.

\subsubsection{First variation}
We will use the following elementary facts about integrals with
power-type singularities, cf.~the paper by Kro\'o and Saff~\cite[Lemmas~2 and~3]{KS88}.

\begin{lemma}\label{lem:power-singularities}
Let $I\subseteq\T$ be an arc.
\begin{enumerate}[\rm (i)]
\item Let $f_n$ and $f$ be measurable functions on $I$ such that
$f_n\to f$ a.e. on $I$ and
\[
|f_n(t)|\le C\biggl(1+\sum_{j=1}^r\,
\Bigl|2\sin\frac{t-\theta_{j,n}}2\Bigr|^\alpha\biggr),
\quad \alpha>-1,
\]
where $C$, $r$, and $\alpha$ are independent of $n$,
and $\theta_{j,n}\in\T$.
Then $f_n\to f$ in $L^1(I)$.

\item Let $\boldsymbol\theta=(\theta_1,\ldots,\theta_r)$,
$\boldsymbol\alpha=(\alpha_1,\ldots,\alpha_r)$, where the $\theta_j$
are pairwise distinct points of $\T$ and differ from the endpoints
of $I$ if $I\ne\T$, and $\alpha_j>-1$.
If $G(t,\boldsymbol\theta,\boldsymbol\alpha)$ is smooth in all its
arguments for~$t$ in a neighborhood of $\overline I$, then the integral
\[
\int_I G(t,\boldsymbol\theta,\boldsymbol\alpha)
\prod_{j=1}^r\,\Bigl|2\sin\frac{t-\theta_j}{2}\Bigr|^{\alpha_j}\,dt
\]
is smooth in $\boldsymbol\theta$ and $\boldsymbol\alpha$.
Moreover, differentiation with respect to $\theta_j$ with
$\alpha_j>0$, at most once in each variable, is valid under
the integral sign.
\end{enumerate}
\end{lemma}

\begin{proof}
Since the majorants in (i) are uniformly bounded in
$L^{1+\varepsilon}(I)$ for some $\varepsilon>0$,
the assertion follows from Vitali's convergence theorem.

To prove (ii), it suffices to consider the integrals over small
pairwise disjoint neighborhoods of fixed radius centered at
the points $\theta_j$ lying in the interior of $I$.
After the substitution $t=\theta_j+u$, the integrand is the product
of $|u|^{\alpha_j}$ and a smooth factor, since
$2\sin(u/2)/u$ extends to a smooth positive function near zero.
Note that 
 differentiation with respect to $\alpha_j$ introduces
powers of $\log|u|$. Thus, smoothness of the integral follows
from the integrability of the functions $|u|^{\alpha_0}\log^m|u|$,
$-1<\alpha_0<\alpha_j$, $m\in \Z_+$.

Since the singularities are separated, the integrands obtained
by formal differentiation at most once with respect to each
variable $\theta_j$ with $\alpha_j>0$ satisfy the assumptions
of (i) locally in the parameters.
Successive differentiations under the integral sign are thus
justified by the fundamental theorem of calculus and Fubini's
theorem.
\end{proof}

We first justify differentiation of the fixed-set functional for all $p>0$.

\begin{lemma}\label{lem:first-variation}
Let $0\ne q\in\V_N$ and $h\in\V_N$. Suppose that at every zero $\vartheta$ of $q$
of multiplicity~$r$, the function $h$ vanishes to order at least $r-1$.
Then, for every $p>0$,
\begin{equation}\label{eq:L1-differentiability}
\frac{|q+\varepsilon h|^p-|q|^p}{\varepsilon} \to p|q|^{p-2}qh \quad\text{in
$L^1(\T)$},\quad \varepsilon\to0.
\end{equation}
In particular, for every bounded measurable function $w$ on $\T$,
\begin{equation}\label{eq:weighted-derivative}
\frac{d}{d\varepsilon} \int_\T w|q+\varepsilon h|^p\,dt\biggr|_{\varepsilon=0}
=p\int_\T w|q|^{p-2}qh\,dt.
\end{equation}
\end{lemma}

\begin{proof}
The left-hand side in~\eqref{eq:L1-differentiability} converges
pointwise to $p|q|^{p-2}qh$ outside the zeros of $q$.
For $p\ge1$ and $0<|\varepsilon|\le1$, its absolute value is bounded by
$p(|q|+|h|)^{p-1}|h|$, which is integrable.

For $0<p<1$, using $|u^p-1|\le|u-1|$,
$u\ge0$, we obtain at every point where $q\ne0$
\[
\Bigl|\frac{|q+\varepsilon h|^p-|q|^p}{\varepsilon}\Bigr|
\le |q|^{p-1}\frac{\bigl||q+\varepsilon h|-|q|\bigr|}{|\varepsilon|}
\le |q|^{p-1}|h|.
\]
Near a zero $\vartheta$ of $q$ of multiplicity $r$, we have
$|q(t)|\asymp|t-\vartheta|^r$ and
$h(t)=O(|t-\vartheta|^{r-1})$. Hence
\[
|q|^{p-1}|h|=O(|t-\vartheta|^{rp-1}),
\]
which is locally integrable since $rp>0$.
Thus,~\eqref{eq:L1-differentiability} follows from the dominated
convergence theorem, and~\eqref{eq:weighted-derivative} follows
by integration.
\end{proof}

Set $h=Cq_1'q_2'$. This function belongs to $\V_N$ and at every zero of $q$
of multiplicity~$r$ it vanishes to order at least $r-1$, since the zeros of
$q_1$ and $q_2$ are disjoint. Thus Lemma~\ref{lem:first-variation} applies.
By~\eqref{eq:real-extremality},
\[
\int_\T(\mathbf1_F-\lambda)|q+\varepsilon h|^p\,dt\ge0,
\]
with equality at $\varepsilon=0$. Differentiation at zero gives
$\int_\T(\mathbf1_F-\lambda)|q|^{p-2}qh\,dt=0$.
Since
\[
h=q\,\frac{q_1'}{q_1}\,\frac{q_2'}{q_2}=qA_1A_2
\]
away from the zeros of $q$, we obtain
\begin{equation}\label{eq:bulk-zero}
\int_\T(\mathbf1_F-\lambda)|q|^pA_1A_2\,dt=0.
\end{equation}

\subsubsection{Second variations of $J$ and $D$}
Put $U=|Cq_1|^p$, $V=|q_2|^p$, and $W=UV=|q|^p$.
Changing the variable in the integral over $F_1+u$, we get
\[
J(u)
=\int_{(F_1+u)\cup F_2}|q_u|^p\,dt=\int_{F_1}U(t)V(t+u)\,dt
+\int_{F_2}U(t-u)V(t)\,dt.
\]
Since $V$ and $U$ are smooth in neighborhoods of $F_1$ and $F_2$,
respectively, we can differentiate twice under the integral sign
for all $p>0$. Using
\[
V'=pVA_2,\quad V''=pV(A_2'+pA_2^2),
\]
and the analogous formulas for $U$, we obtain
\begin{equation}\label{eq:rigid-numerator}
J''(0)=p\int_{F_1}W(A_2'+pA_2^2)\,dt
+p\int_{F_2}W(A_1'+pA_1^2)\,dt.
\end{equation}

For the denominator, by translation invariance we have
\[
D(u-v)=\int_\T U(t-u)V(t-v)\,dt.
\]
Since the zeros of $q_1$ and $q_2$ are disjoint,
Lemma~\ref{lem:power-singularities}(ii) allows us to differentiate
under the integral sign once in $u$ and once in $v$.
Here a zero of multiplicity $r$ contributes a single factor
with exponent $rp$.
Setting $u=v=0$ and using $U'=pUA_1$ and $V'=pVA_2$, we obtain
\begin{equation}\label{eq:rigid-denominator}
D''(0)=-\int_\T U'V'\,dt=-p^2\int_\T WA_1A_2\,dt.
\end{equation}

\subsubsection{The sign of $L''(0)$}
By~\eqref{eq:rigid-denominator} and~\eqref{eq:bulk-zero}, we have
\[
-\lambda D''(0)=\lambda p^2\int_\T WA_1A_2\,dt
=p^2\int_F WA_1A_2\,dt
=p^2\int_{F_1}WA_1A_2\,dt+p^2\int_{F_2}WA_1A_2\,dt.
\]
Combining this with~\eqref{eq:rigid-numerator}, we obtain
\begin{align*}
L''(0)
&=J''(0)-\lambda D''(0)\notag\\
&=p\int_{F_1}W\bigl(A_2'+pA_2(A_1+A_2)\bigr)\,dt
+p\int_{F_2}W\bigl(A_1'+pA_1(A_1+A_2)\bigr)\,dt\notag\\
&=p\int_{F_1}(WA_2)'\,dt+p\int_{F_2}(WA_1)'\,dt,
\end{align*}
where we used $W'=pW(A_1+A_2)$ almost everywhere.
The function $W$ is absolutely continuous since near a zero
$\vartheta$ of $q$ of multiplicity $r$ its derivative is
$O(|t-\vartheta|^{rp-1})$.

Since $q_2$ has no zeros on $F_1$ and $q_1$ has no zeros on $F_2$,
the products $WA_2$ and $WA_1$ are absolutely continuous on these sets,
respectively. Using $W(a_j)=W(b_j)=c^p$, cf. ~\eqref{eq:boundary-values},
we arrive at
\begin{equation*}
L''(0)
=pc^p\biggl(A_2(b_1)-A_2(a_1)
+\sum_{j=2}^K\bigl(A_1(b_j)-A_1(a_j)\bigr)\biggr)
=pc^p\biggl(\int_{F_1}A_2'\,dt+\int_{F_2}A_1'\,dt\biggr).
\end{equation*}
By~\eqref{eq:log-concave} applied to $q_j$, away from its zeros we have
\[
A_j'=(\log|q_j|)''
=-\frac14\sum_{\theta_\nu\in F_j}
\csc^2\frac{t-\theta_\nu}{2}<0,\quad j=1,2.
\]
Since both sums are nonempty, we have $A_2'<0$ on $F_1$
and $A_1'<0$ on $F_2$.
Hence $L''(0)<0$, which contradicts~\eqref{eq:L-min}.
This shows that $K=1$. Hence $F$ and its complement $E$ are arcs,
which proves~\eqref{eq:main-concentration}.
The representation~\eqref{q-F} also gives~\eqref{P-P}.

\subsection{Simplicity of zeros, uniqueness, and strict concavity}

Throughout this subsection, $N$ is fixed.
We also fix $s$ until the last part of the proof.
We may now assume that $E=I_s$ and $F=\T\setminus I_s=[a,b]$, where
$a=s/2$ and $b=2\pi-a$. The real representative $q$ of an extremal
polynomial has the form~\eqref{eq:root-product}, with all its $N$ zeros
in $(a,b)$.

For $p\ge1$, the simplicity of zeros and the uniqueness of the extremal
polynomial admit simpler proofs. However, following the method
of Kro\'o and Saff~\cite{KS88}, we give a unified proof for all $p>0$.
To this end, we need the following lemma on the sign of an integral
when the zeros approach one another.

\begin{lemma}\label{lem:cluster-sign}
Let $0<p_0\le p_1<\infty$, $L>0$, $0<d<\pi$, $r\ge2$, and
\[
q_1(t)=\prod_{j=1}^r2\sin\frac{t-\theta_j}{2},\quad
\theta_1\le\ldots\le\theta_r,\quad
\rho=\frac{\theta_r-\theta_1}{2}\in(0,d),\quad
t_0=\frac{\theta_1+\theta_r}{2}.
\]
Let $g\in L^1(\T)$ be a nonnegative function that is positive
and continuously differentiable on $J:=[t_0-d,t_0+d]$,
with $|(\log g)'|\le L$ on $J$.
Then there exists $\rho_0=\rho_0(p_0,p_1,L,d,r)>0$ such that
for $\rho\le\rho_0$ and all $p\in[p_0,p_1]$ we have
\begin{equation*}
\int_\T \frac{g(t)|q_1(t)|^p}
{4\sin\frac{t-\theta_1}{2}\sin\frac{t-\theta_r}{2}}\,dt>0.
\end{equation*}
\end{lemma}

\begin{proof}
Since the integrand is nonnegative outside $J$, it suffices
to prove
\[
I:=\frac{1}{g(t_0)\rho^{rp-1}}
\int_J \frac{g(t)|q_1(t)|^p}
{4\sin\frac{t-\theta_1}{2}\sin\frac{t-\theta_r}{2}}\,dt>0.
\]
Put
$s_j=(\theta_j-t_0)/\rho$, $-1=s_1\le\ldots\le s_r=1$.
Making the substitution $t=t_0+\rho y$, we obtain
\[
I=\int_{-d/\rho}^{d/\rho}
G_\rho(y)\,\frac{|P(y)|^p}{y^2-1}\,dy,
\]
where
\[
P(y)=\prod_{j=1}^r(y-s_j),\quad
G_\rho(y)=\frac{g(t_0+\rho y)}{g(t_0)}\,
\frac{\prod_{j=1}^r S(\rho(y-s_j))^p}
{S(\rho(y+1))S(\rho(y-1))},
\]
and $S(v)=\sin(v/2)/(v/2)$.
Note that since $S(v)>0$ for $|v|<2\pi$ and
$\rho|y-s_j|\le d+\rho<2\pi$ for $|y|\le d/\rho$,
we have $G_\rho(y)>0$ on $[-d/\rho,d/\rho]$.

By~\cite[Lemma~1]{KS88}, for $rp<1$ we have
\[
\int_\R\frac{|P(y)|^p}{y^2-1}\,dy=
\int_\R\frac{|(y^2-1)\prod_{j=2}^{r-1}(y-s_j)|^p}{y^2-1}\,dy>0,
\]
while for $rp\ge1$ this integral is $+\infty$.
It follows that there exist $R=R(p_0,p_1,r)>1$ and
$c=c(p_0,p_1,r)>0$ such that
\[
\int_{-R}^R\frac{|P(y)|^p}{y^2-1}\,dy\ge c.
\]
Indeed, for each $R>1$, the integral is continuous in $p$
and $s_j$ by dominated convergence, since for $|y|\le R$
we have $|y-s_j|\le R+1$, $|y^2-1|\le(R+1)^2$, and hence
\begin{equation}\label{eq:cluster-majorant}
\frac{|P(y)|^p}{|y^2-1|}
\le (R+1)^{rp_1-2p_0}|y^2-1|^{p_0-1}.
\end{equation}
The assertion now follows from the monotonicity of the integral
in $R$ and the compactness of $[p_0,p_1]$ and the simplex
$-1=s_1\le\ldots\le s_r=1$.

Returning to $I$, for $\rho\le d/R$ we obtain
\[
I\ge\int_{-R}^R G_\rho(y)\,\frac{|P(y)|^p}{y^2-1}\,dy,
\]
since the integrand is nonnegative for $R<|y|\le d/\rho$.

We now show that
\begin{equation}\label{eq:G-rho}
G_\rho(y)=1+o(1),\quad \rho\to0,
\end{equation}
uniformly for $|y|\le R$ and all admissible parameters.
By the mean value theorem,
\[
\log\frac{g(t_0+\rho y)}{g(t_0)}
=\rho y(\log g)'(t_0+\xi\rho y),\quad
\xi\in(0,1).
\]
Since $|(\log g)'|\le L$, we have
\[
e^{-L\rho R}\le\frac{g(t_0+\rho y)}{g(t_0)}
\le e^{L\rho R},\quad |y|\le R.
\]
Hence,
\[
\sup_{|y|\le R}\,
\Bigl|\frac{g(t_0+\rho y)}{g(t_0)}-1\Bigr|
\le e^{L\rho R}-1\to0.
\]
Moreover, by the continuity of $S$ at zero,
\[
\sup_{|y|\le R,\; |s|\le1}\,
|S(\rho(y-s))-1|
\le\sup_{|v|\le\rho(R+1)}|S(v)-1|\to0.
\]
Since $r$ is fixed and $x^p$ is uniformly continuous on
$[1/2,3/2]\times[p_0,p_1]$ as a function of $(x,p)$,
the second factor in $G_\rho(y)$ also tends to $1$ uniformly.
This proves~\eqref{eq:G-rho}.

By~\eqref{eq:G-rho} and~\eqref{eq:cluster-majorant}, we obtain
\[
I\ge\int_{-R}^R G_\rho(y)\,\frac{|P(y)|^p}{y^2-1}\,dy
=\int_{-R}^R\frac{|P(y)|^p}{y^2-1}\,dy+o(1)
\ge c+o(1)>0
\]
for sufficiently small $\rho>0$.
\end{proof}

\begin{remark}\label{rem-q1-q2}
Below, we apply Lemma~\ref{lem:cluster-sign} to polynomials
$q\in\mathcal V_N$ with all $N$ zeros in the interior of $F=[a,b]$
in the following setting:
\[
q=q_1q_2,\quad
q_1(t)=\prod_{j=1}^r2\sin\frac{t-\theta_j}{2},\quad
g(t)=(\mathbf1_F-\mu)(\cos a-\cos t)|q_2(t)|^p,
\]
where $\mu=\mu(p,q)\in(0,1)$.
Since $b=2\pi-a$, the function $g$ is nonnegative on $\T$.
The interval $[\theta_1,\theta_r]$ containing the zeros of $q_1$
is separated from the endpoints of $F$ and the zeros of $q_2$
by a distance of at least $2d$ for some $0<d<(b-a)/2$.
This implies that $g$ is positive and smooth
on $J=[t_0-d,t_0+d]$, where $t_0=(\theta_1+\theta_r)/2$, and
\[
|(\log g)'(t)|=\frac12\biggl|
\cot\frac{t-a}{2}+
\cot\frac{t-b}{2}+
p\sum_{j=r+1}^N\cot\frac{t-\theta_j}{2}
\biggr|
\le\frac{2+p(N-r)}{2\sin\frac d2},
\]
where $\theta_{r+1},\ldots,\theta_N$ are the zeros of $q_2$.
Thus, for fixed $N$ and $d$, Lemma~\ref{lem:cluster-sign}
applies for sufficiently small positive $\theta_r-\theta_1$,
uniformly in $p\in[p_0,p_1]\subset(0,\infty)$ and $\mu\in(0,1)$.
\end{remark}

\subsubsection{Simplicity of zeros}

Let $q$ be a real representative of an extremal polynomial.
Recall that $\lambda=1-\mc_{N,p}^{*}(s)\in(0,1)$.
Suppose that $q$ has a zero $\vartheta\in(a,b)$ of multiplicity $r\ge2$.
Put
\[
h(t)=-\frac{(\cos a-\cos t)q(t)}
{4\sin^2\frac{t-\vartheta}{2}}\in\V_N,\quad
q_\varepsilon=q+\varepsilon h.
\]
For sufficiently small $\varepsilon>0$, the trigonometric polynomial of degree one
\[
4\sin^2\frac{t-\vartheta}{2}-\varepsilon(\cos a-\cos t)
\]
is negative at $\vartheta$ and positive at any two fixed points
of $(a,b)$ on either side of $\vartheta$.
Consequently, it has two simple zeros $\theta_1<\vartheta<\theta_r$
converging to $\vartheta$ as $\varepsilon\to0$, and
\[
4\sin^2\frac{t-\vartheta}{2}-\varepsilon(\cos a-\cos t)
=4C_\varepsilon\sin\frac{t-\theta_1}{2}
\sin\frac{t-\theta_r}{2},\quad C_\varepsilon>0.
\]
Thus, in passing from $q$ to $q_\varepsilon$,
two of the $r$ zeros at $\vartheta$ move to $\theta_1$ and $\theta_r$,
while the remaining $N-2$ zeros stay fixed.

At each multiple zero of $q_\varepsilon$, the function $h$
vanishes to at least the same order.
Hence, by Lemma~\ref{lem:first-variation},
with $w=\mathbf1_F-\lambda$ we have
\[
\frac{d}{d\varepsilon}\int_\T w|q_\varepsilon|^p\,dt
=p\int_\T w|q_\varepsilon|^{p-2}q_\varepsilon h\,dt
=-\frac{p}{C_\varepsilon}\int_\T
\frac{w(t)(\cos a-\cos t)|q_\varepsilon(t)|^p}
{4\sin\frac{t-\theta_1}{2}\sin\frac{t-\theta_r}{2}}\,dt.
\]
It is easy to check that the conditions of Remark~\ref{rem-q1-q2}
are satisfied for sufficiently small $\varepsilon>0$.
Thus, by Lemma~\ref{lem:cluster-sign}, the last integral is positive.

Consequently, the integral $\int_\T w|q_\varepsilon|^p\,dt$
is strictly decreasing for sufficiently small $\varepsilon>0$
and continuous at $\varepsilon=0$. Since $q_0=q$,
the extremality of $q$ and~\eqref{eq:real-extremality} give
\[
0\le\int_\T w|q_\varepsilon|^p\,dt
<\int_\T w|q|^p\,dt=0,
\]
a contradiction. Hence all $N$ zeros are simple.

\subsubsection{Uniqueness}\label{sec:uniqueness}
For a nonzero polynomial $q(t)=C\prod_{j=1}^N2\sin\frac{t-\theta_j}{2}$
with simple zeros in $(a,b)$, consider the functional $\Lambda_p(q,F)$
as a function of the vector of zeros $\boldsymbol\theta=(\theta_1,\ldots,\theta_N)$:
\begin{equation}\label{eq:H-definition}
H(p,\boldsymbol\theta)=\Lambda_p(q,F)=
\frac{\int_F|q|^p\,dt}{\int_\T|q|^p\,dt},\quad
\boldsymbol\theta\in\Omega=\{a<\theta_1<\ldots<\theta_N<b\}\subset \R^N.
\end{equation}
We will show that the number of stationary points of $H(p,\Cdot)$
is independent of $p>0$ and is equal to one for $p=1$.

Clearly, the function $H$ is independent of $C$, so we keep
this factor fixed in what follows. Moreover, $H$ is continuous
for $\boldsymbol\theta\in\overline\Omega$ and $p>0$
and smooth for $\boldsymbol\theta\in\Omega$ and $p>0$.
Since the zeros of $q$ are simple and lie in $(a,b)$,
the smoothness of $H$ follows from Lemma~\ref{lem:power-singularities}(ii).

As in Subsection~\ref{sec:algebra}, for brevity we put
\[
W=|q|^p,\quad D=\int_\T W\,dt,\quad
w_H=\mathbf1_F-H,
\]
\[
A_j(t)=\frac12\cot\frac{t-\theta_j}{2},\quad
\partial_j=\frac{\partial}{\partial\theta_j},\quad j=1,\ldots,N.
\]

\begin{lemma}\label{lem:H-stationarity}
Let $p>0$ and let $\boldsymbol\theta\in\Omega$ be a stationary point
of $H(p,\Cdot)$, i.e.,
\begin{equation}\label{eq:H-stationary-point}
\partial_i H(p,\boldsymbol\theta)=0,\quad i=1,\ldots,N.
\end{equation}
Then
\begin{equation}\label{eq:H-stationarity}
\int_\T w_H|q|^{p-2}qh\,dt=0,\quad h\in\V_N.
\end{equation}
Moreover, the Hessian of $H(p,\Cdot)$ at $\boldsymbol\theta$
is diagonal and positive definite. In particular,
the stationary point is nondegenerate.
\end{lemma}

\begin{proof}
We first derive two identities valid throughout $\Omega$.
Since $\partial_i W=-pWA_i$, we have
\begin{equation}\label{eq:H-first-derivatives}
D\,\partial_i H=-p\int_\T w_HWA_i\,dt.
\end{equation}
Consider a simultaneous translation of all zeros by $u$.
Under this translation, $q(t)$ becomes $q(t-u)$,
while the denominator $D$ remains unchanged. Hence
\[
H(p,\boldsymbol\theta+u(1,\ldots,1))
=\frac1D\int_a^b W(t-u)\,dt
=\frac1D\int_{a-u}^{b-u}W(t)\,dt.
\]
Differentiating this identity with respect to $u$ at $u=0$, we obtain
\begin{equation}\label{eq:H-sum-derivatives}
\sum_{j=1}^N\partial_j H=\frac{W(a)-W(b)}{D}.
\end{equation}

We now evaluate these identities and their derivatives
at the stationary point $\boldsymbol\theta$.
By~\eqref{eq:H-first-derivatives}, identity~\eqref{eq:H-stationarity}
holds for $h=qA_i$, $i=1,\ldots,N$, and for $h=q$ it follows
from the definition of $H$.
Since $(qA_i)(\theta_j)=\delta_{ij}q'(\theta_j)$,
the polynomials $q,qA_1,\ldots,qA_N$ form a basis of $\V_N$.
This proves~\eqref{eq:H-stationarity}.

Differentiating~\eqref{eq:H-first-derivatives} with respect
to $\theta_j$ for $i\ne j$ and using $\partial_j A_i=0$
and $\partial_i H=\partial_j H=0$, we obtain
\[
\partial_j\partial_i H
=\frac{p^2}{D}\int_\T w_HWA_iA_j\,dt=0,
\]
where the last equality follows from~\eqref{eq:H-stationarity}
with $h=qA_iA_j\in\V_N$.
The differentiations under the integral sign are justified
by Lemma~\ref{lem:power-singularities}(ii).

By~\eqref{eq:H-sum-derivatives} and~\eqref{eq:H-stationary-point},
we have
$W(a)=W(b)>0$, where the strict inequality follows from the fact
that all zeros of $q$ lie in $(a,b)$.
Differentiating~\eqref{eq:H-sum-derivatives} with respect to $\theta_i$
and using $\partial_i\partial_j H=0$ for $j\ne i$, we obtain
\[
\partial_i^2 H
=\sum_{j=1}^N\partial_i\partial_j H
=\frac{pW(a)}{D}\,\bigl(A_i(b)-A_i(a)\bigr)>0,
\]
since $A_i$ is strictly decreasing on $[b,a+2\pi]$
and is $2\pi$-periodic.
\end{proof}

\begin{lemma}\label{lem:H-compactness}
For every interval $[p_0,p_1]\subset(0,\infty)$, there exists
a compact set $K\subset\Omega$ containing all stationary points
of the functions $H(p,\Cdot)$, $p\in[p_0,p_1]$.
\end{lemma}

\begin{proof}
It suffices to show that there exists $\delta>0$ such that
for every $p\in[p_0,p_1]$ and every stationary point
$\boldsymbol\theta$ of $H(p,\Cdot)$,
\[
\theta_1-a\ge\delta,\quad b-\theta_N\ge\delta,\quad
\theta_{j+1}-\theta_j\ge\delta,\quad j=1,\ldots,N-1.
\]
Otherwise, there exists a sequence of stationary points such that,
after passing to a subsequence,
$p\to p_*\in[p_0,p_1]$ and
$\boldsymbol\theta\to\boldsymbol\theta_*\in\partial\Omega$.
We denote the limiting values of the quantities involved
by the subscript~$*$. Note that $0<H_*<1$.
We use condition~\eqref{eq:H-stationarity} in the form
$\int_\T w_HW(h/q)\,dt=0$, $h\in\V_N$.

If $\theta_j\to a$, consider the polynomial
\[
h(t)=q(t)\,\frac{\sin\frac{t-b}{2}}{\sin\frac{t-\theta_j}{2}}\in\V_N.
\]
Then by~\eqref{eq:H-stationarity} we have
\[
0=\int_\T w_HW\,\frac{\sin\frac{t-b}{2}}
{\sin\frac{t-\theta_j}{2}}\,dt
\to\int_\T w_{H_*}W_*\,
\frac{\sin\frac{t-b}{2}}{\sin\frac{t-a}{2}}\,dt<0.
\]
The passage to the limit follows from Lemma~\ref{lem:power-singularities}(i),
since the integrands are bounded in absolute value by
$C_1\bigl|\sin\frac{t-\theta_j}{2}\bigr|^{p_0-1}$.
The last inequality follows from the fact that
$\sin\frac{t-b}{2}/\sin\frac{t-a}{2}$ and $w_{H_*}$
have opposite signs a.e. on $\T$.
The case $\theta_j\to b$ is treated similarly.

Next, after relabeling the zeros, we may assume that
$\theta_1<\ldots<\theta_r$, $r\ge2$, are all the zeros
converging to some point $\vartheta\in(a,b)$.
Replacing the two sine factors of $q$ corresponding to
$\theta_1$ and $\theta_r$ by the factor $\cos a-\cos t$, we obtain
\[
0=\int_\T \frac{w_H(\cos a-\cos t)W}{4\sin\frac{t-\theta_1}{2}\sin\frac{t-\theta_r}{2}}\,dt>0.
\]
The last inequality follows from Lemma~\ref{lem:cluster-sign},
since for sufficiently large indices of the sequence
the conditions of Remark~\ref{rem-q1-q2} are satisfied
with $\mu=H$ and a fixed $d>0$.
This contradiction completes the proof.
\end{proof}

\begin{lemma}\label{lem:H-p1}
For $p=1$, the function $H(1,\Cdot)$ has at most one stationary point
in $\Omega$.
\end{lemma}

\begin{proof}
Let $q_1$ and $q_2$ correspond to two stationary points, with
$\mu_j=\Lambda_1(q_j,F)$ and $\mu_1\ge\mu_2$.
Without loss of generality, we may assume that $q_1(0),q_2(0)>0$.
Since neither polynomial vanishes on $I_s$,
both are positive there.
Applying~\eqref{eq:H-stationarity} with $q=q_1$, $h=q_2$
and using the definition of $\mu_2$, we have
\[
\int_\T(\mathbf1_F-\mu_1)\sign(q_1)q_2\,dt
=\int_\T(\mathbf1_F-\mu_2)|q_2|\,dt=0.
\]
Subtracting the second integral from the first and using
the fact that $\sign(q_1)q_2=|q_2|$ on $I_s$ and
$\sign(q_1)q_2\le|q_2|$ on $F$, we obtain
\begin{align*}
0&=(\mu_2-\mu_1)\int_{I_s}|q_2|\,dt
+(1-\mu_1)\int_F\sign(q_1)q_2\,dt
-(1-\mu_2)\int_F|q_2|\,dt\\
&\le(\mu_2-\mu_1)\int_\T|q_2|\,dt\le0.
\end{align*}
Thus, equality holds throughout. In particular,
$\mu_1=\mu_2$, and the first equality gives
\[
(1-\mu_1)\int_F\bigl(|q_2|-\sign(q_1)q_2\bigr)\,dt=0.
\]
As $1-\mu_1>0$, the signs of $q_1$ and $q_2$ coincide almost
everywhere on $F$. Since all their zeros are simple and lie
in the interior of $F$, the zeros themselves coincide.
Thus, the two stationary points coincide.
\end{proof}

To complete the proof of uniqueness, we show that the number
of stationary points of $H(p,\Cdot)$ is constant in $p$.

Fix $p_*>0$. By Lemmas~\ref{lem:H-stationarity}
and~\ref{lem:H-compactness}, the set of stationary points
of $H(p_*,\Cdot)$ is compact and consists of isolated points.
Hence it is finite.
By the implicit function theorem applied to
the system~\eqref{eq:H-stationary-point},
each of these points has a neighborhood in which, for all $p$
sufficiently close to $p_*$, there is exactly one stationary point
of $H(p,\Cdot)$. We may assume that these neighborhoods
are pairwise disjoint.

There are no other stationary points for $p$ sufficiently close
to $p_*$. Otherwise, by Lemma~\ref{lem:H-compactness}, a sequence
of stationary points outside these neighborhoods with $p\to p_*$
would have a subsequence converging to a stationary point
of $H(p_*,\Cdot)$ outside these neighborhoods, which is a contradiction.

Thus, the number of stationary points is locally constant
and hence constant on $(0,\infty)$.
Since for every $p>0$ there exists an extremal polynomial
corresponding to a stationary point of $H(p,\Cdot)$ in $\Omega$,
by Lemma~\ref{lem:H-p1} this number is equal to one.
This proves the uniqueness of the extremal polynomial
up to a constant factor.

\subsubsection{Evenness of the extremal real representative}
\label{sec:evenness}

Since $F=[s/2,2\pi-s/2]$ is symmetric about zero on $\T$,
the polynomial $q(-t)$ is also extremal.
By uniqueness, $q(-t)=cq(t)$ for some $c\ne0$.
Since $q(0)\ne0$, we have $c=1$, so $q$ is even.

\subsubsection{The function $C(s)=\mc_{N,p}^*(s)$
 is concave
}

Fix $p>0$ and let $s$ vary in $(0,2\pi)$.
In contrast to Subsection~\ref{sec:uniqueness}, it is convenient
to denote the function in~\eqref{eq:H-definition} by
$H(s,\boldsymbol\theta)$.
Then
\begin{equation}\label{C-H}
C(s)=1-H(s,\boldsymbol\theta(s)),
\end{equation}
where
\[
H(s,\boldsymbol\theta)
=\int_{s/2}^{2\pi-s/2}R(t)\,dt,\quad
R(t)=R(t,\boldsymbol\theta)=\frac{W(t)}{D}
=\frac{|q(t)|^p}{\int_\T|q|^p\,dt},\quad
q(t)=q(t,\boldsymbol\theta),
\]
and the vector of zeros
$\boldsymbol\theta(s)=(\theta_1(s),\ldots,\theta_N(s))$
of the real representative of the extremal polynomial
is the unique stationary point of $H$ with respect to
$\boldsymbol\theta$.

The smoothness of $H$ in $\boldsymbol\theta$ was established
in Subsection~\ref{sec:uniqueness}.
Since the endpoints of the interval of integration are not zeros
of $q$, the function $H$ is jointly smooth in $s$
and $\boldsymbol\theta$.
By Lemma~\ref{lem:H-stationarity} and the implicit function theorem,
$\boldsymbol\theta(s)$ depends smoothly on $s$, and hence $C(s)$
is smooth.

Differentiating~\eqref{C-H} and using the stationarity
condition~\eqref{eq:H-stationary-point} and the evenness
of the extremizer $q(t,\boldsymbol\theta(s))$ established
in Subsection~\ref{sec:evenness}, we obtain
\begin{equation}\label{eq:C-first-derivative}
C'(s)=-\partial_sH
=\frac12\bigl(R(s/2)+R(-s/2)\bigr)
=R(s/2)=R(-s/2)>0.
\end{equation}
Here and below, all derivatives with respect to $\boldsymbol\theta$
are evaluated at $\boldsymbol\theta(s)$.

As in the derivation of~\eqref{eq:H-sum-derivatives},
differentiating the identity
\[
R(t,\boldsymbol\theta+u(1,\ldots,1))
=R(t-u,\boldsymbol\theta)
\]
with respect to $u$ at $u=0$, we obtain
$\partial_tR(s/2)=-\sum_{i=1}^N\partial_iR(s/2)$.
Hence, by~\eqref{eq:C-first-derivative},
\begin{equation}\label{eq:C-second-derivative}
C''(s)=\frac12\,\partial_tR(s/2)
+\sum_{i=1}^N\partial_iR(s/2)\,\frac{d\theta_i}{ds}
=\sum_{i=1}^N\partial_iR(s/2)
\Bigl(\frac{d\theta_i}{ds}-\frac12\Bigr).
\end{equation}

We have
\begin{equation}\label{eq:R-derivative-sign}
\partial_iR(-s/2)<0<\partial_iR(s/2),\quad i=1,\ldots,N.
\end{equation}
Indeed, by stationarity,
$\int_{-s/2}^{s/2}\partial_iR\,dt=-\partial_iH=0$.
On the other hand, the function
$\partial_iR(t)/R(t)=-pA_i(t)-\partial_iD/D$
is strictly increasing on $[-s/2,s/2]$, since
$A_i(t)=\frac12\cot\frac{t-\theta_i}{2}$
is strictly decreasing on this interval.
Thus, by the positivity of $R$, the ratio $\partial_iR(t)/R(t)$ changes sign
from negative to positive in the interior of the interval,
which proves~\eqref{eq:R-derivative-sign}.

We now compute $d\theta_i/ds$.
Since the Hessian is diagonal (Lemma~\ref{lem:H-stationarity}),
differentiating $\partial_iH=0$ with respect to $s$, we obtain
\[
0=\partial_s\partial_iH
+\sum_{j=1}^N\partial_j\partial_iH\,\frac{d\theta_j}{ds}
=-\frac12\bigl(\partial_iR(s/2)+\partial_iR(-s/2)\bigr)
+\partial_i^2H\,\frac{d\theta_i}{ds}.
\]
Similarly, differentiating~\eqref{eq:H-sum-derivatives}
with respect to $\theta_i$, we obtain
\[
\partial_i^2H=\sum_{j=1}^N\partial_i\partial_jH
=\partial_iR(s/2)-\partial_iR(-s/2).
\]
Consequently, by~\eqref{eq:R-derivative-sign},
\begin{equation}\label{eq:zeros-motion}
\frac{d\theta_i}{ds}
=\frac12\,
\frac{\partial_iR(s/2)+\partial_iR(-s/2)}
{\partial_iR(s/2)-\partial_iR(-s/2)}.
\end{equation}
Substituting~\eqref{eq:zeros-motion} into~\eqref{eq:C-second-derivative}
and using~\eqref{eq:R-derivative-sign} again, we obtain
\[
C''(s)=\sum_{i=1}^N
\frac{\partial_iR(s/2)\,\partial_iR(-s/2)}
{\partial_iR(s/2)-\partial_iR(-s/2)}<0.
\]
Thus, $C(s)$ is strictly concave on $(0,2\pi)$.

This completes the proof of Theorem~\ref{thm:main}$'$
and hence of Theorem~\ref{thm:main}. \qed

\subsection{The case $p=0$}
Here the exact constant and uniqueness of the extremal pair follow
directly from polynomial factorization, Jensen's formula, and an elementary
rearrangement inequality.

\begin{proof}[Proof of Proposition~\ref{prop:add-L0}]
Set $\tau=2\pi-s$ and $k(t)=\log|1-e^{it}|$. The function $k$ is strictly increasing with
the circular distance from zero, so for every measurable $F\subset\T$ of measure~$\tau$ and every $\theta\in\T$,
\begin{equation}\label{eq:add-log-rearr}
\frac1\tau\int_F k(t-\theta)\,dt\ge\ell(\tau)=\frac4\tau\int_0^{\tau/4}\log(2\sin x)\,dx,
\end{equation}
with equality only for an arc of length $\tau$ centered at
$\theta$.

Let
\begin{equation}\label{P-fact}
P(z)=a\prod_{j=1}^{d}(z-\rho_je^{i\theta_j}),\quad d\le N.
\end{equation}
For $r_j=\min\{\rho_j,\rho_j^{-1}\}$ when $\rho_j>0$ and $r_j=0$ when $\rho_j=0$,
we have
\[
\log|e^{it}-\rho_je^{i\theta_j}|-\log\max(1,\rho_j)=
\log|1-r_je^{i(t-\theta_j)}|.
\]
For $r_j<1$, the right-hand side is the Poisson integral of $k$
at $r_je^{i(t-\theta_j)}$, while for $r_j=1$ it equals $k(t-\theta_j)$.
Thus, by~\eqref{eq:add-log-rearr},
\[
\frac1\tau\int_F
\bigl(\log|e^{it}-\rho_je^{i\theta_j}|-\log\max(1,\rho_j)\bigr)\,dt
\ge\ell(\tau).
\]
The inequality is strict if $r_j<1$, since the corresponding
Poisson measure has full support on $\T$ and equality
in~\eqref{eq:add-log-rearr} is possible for at most one center.

Consequently, by Jensen's formula,
\[
\log\frac{\|P(e^{i\Cdot})\|_{0,F}}{\|P(e^{i\Cdot})\|_{0,\T}}
=\frac1\tau\sum_{j=1}^{d}\int_F
\bigl(\log|e^{it}-\rho_je^{i\theta_j}|-\log\max(1,\rho_j)\bigr)\,dt
\ge d\ell(\tau)\ge N\ell(\tau).
\]
The last inequality uses $\ell(\tau)<0$, which holds
because $k$ increases strictly with the circular distance from zero
and $\int_\T k\,dt=0$.

Equality holds if and only if $d=N$, $r_j=1$ for all $j$,
and $F$ is an arc centered at each~$\theta_j$.
Thus all the $\theta_j$ coincide. After a rotation, their common
value is $\pi$, so $E=I_s$ and $P(z)=a(z+1)^N$.
This proves~\eqref{eq:add-L0} and the uniqueness of the extremal pair.
\end{proof}

By the definition of $\ell$ and~\eqref{eq:add-L0}, as $s\downarrow0$,
we have
\begin{equation*}
\ell(2\pi-s)=-\frac{\log2}{2\pi}\,s+O(s^2),\quad
\mathcal R_{N,0}^{*}(s)=1+\frac{N\log2}{2\pi}\,s+O_N(s^2).
\end{equation*}

\subsection{Continuity in $p$ and the case $p=\infty$}\label{sec:infty}

As a consequence of Theorem~\ref{thm:main}, we give an independent
proof of the optimality of arcs in the result of Tikhonov
and Yuditskii~\cite{TY}.

\begin{proposition}\label{prop:infty-limit}
For fixed $N\ge0$ and $0<s<2\pi$, the function
$p\mapsto\mathcal R_{N,p}^{*}(s)$ is continuous on $[0,\infty]$.
Moreover,
\begin{equation}\label{eq:Rp-limit-exact}
\mathcal R_{N,\infty}^{*}(s)=\mathcal R_{N,\infty}(I_s).
\end{equation}
\end{proposition}

\begin{proof}
For $N=0$, the assertion is clear. Let $N\ge1$.
For $0<p<\infty$, continuity follows from~\eqref{eq:main}
and finite-dimensional compactness.

To prove continuity at $p=0$, normalize by
$\|P(e^{i\Cdot})\|_{\infty,\T}=1$ and set $v=\log|P(e^{i\Cdot})|\le0$.
The factorization above gives
\[
v(t)=\log\|P(e^{i\Cdot})\|_{0,\T}
+\sum_{j=1}^{d}\log|1-r_je^{i(t-\theta_j)}|,
\quad 0\le r_j\le1,\quad d\le N.
\]
Since $\max_\T v=0$, we have
$-N\log2\le\log\|P(e^{i\Cdot})\|_{0,\T}\le0$.
Moreover, by the Poisson representation above,
\[
\bigl\|\log|1-re^{i\Cdot}|\bigr\|_{L^2(\T)}
\le\|k\|_{L^2(\T)}<\infty,\quad 0\le r\le1.
\]
Hence $\int_\T |v|^2\,dt=O_N(1)$ uniformly in $P$.

Since $0\le e^{pv}-1-pv\le p^2v^2/2$ for $v\le0$,
for any measurable set $G\subset\T$ of fixed positive measure we have
\[
\frac1{|G|}\int_G|P(e^{i\Cdot})|^p\,dt
=1+\frac p{|G|}\int_G v\,dt+O_{N,|G|}(p^2),
\]
uniformly in $P$ and $G$. Consequently,
\[
\log\|P(e^{i\Cdot})\|_{p,G}
=\log\|P(e^{i\Cdot})\|_{0,G}+O_{N,|G|}(p).
\]
Applying this estimate to $G=\T$ and $G=F$, where $|F|=2\pi-s$,
and taking the supremum, we obtain continuity at $p=0$.

For each fixed measurable set $G\subset\T$ of positive measure,
the functionals $\|P(e^{i\Cdot})\|_{p,G}$
increase to $\|P(e^{i\Cdot})\|_{\infty,G}$ as $p\to\infty$.
By Dini's theorem and monotonicity in $p$, the convergence is
uniform on the compact set of normalized polynomials.
In particular, the uniform convergence at both endpoints implies
that $\|P(e^{i\Cdot})\|_{p,G}$ is jointly continuous in
$p\in[0,\infty]$ and the coefficients of $P\ne0$.

Applying this to $G=\T$ and $G=\T\setminus I_s$
and using~\eqref{eq:main}, we obtain
\[
\lim_{p\to\infty}\mathcal R_{N,p}^{*}(s)
=\mathcal R_{N,\infty}(I_s),
\]
since $\|P(e^{i\Cdot})\|_{\infty,\T\setminus I_s}$
is bounded away from zero on this (compact) set.

On the other hand, for every measurable $E\subset\T$ with $|E|=s$
and $0\ne P\in\mathcal P_N$, we have
\[
\frac{\|P(e^{i\Cdot})\|_{p,\T}}
{\|P(e^{i\Cdot})\|_{p,\T\setminus E}}
\le\mathcal R_{N,p}^{*}(s).
\]
Passing to the limit as $p\to\infty$ and taking the supremum
over $P$ and $E$, we obtain
$\mathcal R_{N,\infty}^{*}(s)\le\mathcal R_{N,\infty}(I_s)$.
The reverse inequality is clear. 
This proves~\eqref{eq:Rp-limit-exact} and continuity at $p=\infty$.
\end{proof}

\section{Asymptotic results}\label{sec-classic}

In this section, we formulate and prove Propositions~\ref{prop:R-small-uniform}
and~\ref{prop:R-near-full}, which imply Theorem~\ref{thm:R-asymp}.
Theorem~\ref{thm:main} allows us to restrict the proof of
Proposition~\ref{prop:R-near-full} to the case of an arc.

\subsection{The case $s\downarrow0$}

\begin{proposition}\label{prop:R-small-uniform}
The following assertions hold.

\begin{enumerate}[\rm (i)]
\item For each $N\ge1$,
\[
a_{N,p}\sim a_{N,0}=\frac{\log2}{2\pi}N,\quad p\to0,\quad
a_{N,2}=\frac{N}{4\pi},\quad
a_{N,p}\sim\frac{N}{2\sqrt{2\pi p}},\quad p\to\infty.
\]

\item Uniformly over $N\ge1$ and $0\le p<\infty$,
\begin{equation}\label{a-n-p}
\frac{1}{8\pi}\,\frac{N}{\sqrt{1+p}}
\le a_{N,p}\le
\frac{1}{2}\,\frac{N}{\sqrt{1+p}}.
\end{equation}

\item Set $a_{N,\infty}=0$. Then, uniformly over
$N\ge1$ and $0\le p\le\infty$,
\[
\mathcal R_{N,p}^{*}(s)=1+a_{N,p}s+O((Ns)^2),\quad Ns\to0.
\]
\end{enumerate}
\end{proposition}

\begin{proof}
(i) We have $\mathcal N_{N,0}=2^N$, with extremizer $(1+z)^N$
(see~\cite{Arestov80}; this also follows directly from
the factorization~\eqref{P-fact} and Jensen's formula).
By the uniform convergence proved in Subsection~\ref{sec:infty},
$\mathcal N_{N,p}\to\mathcal N_{N,0}$ as $p\downarrow0$.
Hence
\[
\mathcal N_{N,p}^p=1+Np\log2+o_N(p)\quad\text{and}\quad
a_{N,p}\to\frac{N\log2}{2\pi}.
\]

For $p=2$, orthogonality of the exponentials and the Cauchy--Schwarz
inequality give $\mathcal N_{N,2}^2=N+1$, with extremizer
$1+z+\cdots+z^N$. Hence $a_{N,2}=N/(4\pi)$.

By~\cite[Theorem~2]{Instanes}, for $p\ge1$,
\[
\mathcal N_{N,p}^p\le\frac{N2^p}{B_p}
\sim N\sqrt{\pi p/2},\quad p\to\infty.
\]
For the reverse asymptotic bound, take $0<\delta<1$ and
\[
q_\delta(t)=(1-\delta)\cos(Nt/2)+\delta\cos^N(t/2)\in\V_N.
\]
Its modulus has a unique maximum $1$ on $\T$, attained at zero, and
$-q_\delta''(0)\to N^2/4$ as $\delta\downarrow0$. Laplace's method gives
\[
\liminf_{p\to\infty}p^{-1/2}\mathcal N_{N,p}^p
\ge\sqrt{-2\pi q_\delta''(0)}.
\]
Letting $\delta\downarrow0$, we obtain
$\mathcal N_{N,p}^p\sim N\sqrt{\pi p/2}$ and
$a_{N,p}\sim N/(2\sqrt{2\pi p})$.

For the proof of (ii), we use the Nikol'skii constant $\mathcal L_p$ for entire functions
of exponential type at most one, defined in~\eqref{Lp-const-def}.
The estimates of~\cite[Theorem~1]{GorMar18} for even degrees, together
with the monotonicity of $\mathcal N_{N,p}$ in $N$, give
\begin{equation}\label{eq:GorMar-Nikolskii}
2\pi\lfloor N/2\rfloor\mathcal L_p^p\le\mathcal N_{N,p}^p
\le2\pi\bigl(\lceil N/2\rceil+\lceil p^{-1}\rceil\bigr)\mathcal L_p^p,
\quad p>0.
\end{equation}

(ii) Let $0<p<\infty$. We first show that
\begin{equation}\label{eq:Lp-global}
\frac{1}{2\pi}\,\frac{p}{\sqrt{1+p}}
\le\mathcal L_p^p\le\frac{1}{2}\,\frac{p}{\sqrt{1+p}}.
\end{equation}
Indeed, set
\[
g_m(x)=\Bigl(\frac{\sin(x/(2m))}{x/(2m)}\Bigr)^{2m},
\quad m=\max\,\{1,\lceil p^{-1}\rceil\}.
\]
Then $g_m\in\PW_1^p(\R)$, $g_m(0)=1$, and Ball's inequality~\cite{Ball}
gives $\|g_m\|_{L^p(\R)}^p\le2\pi\sqrt{m/p}$.
Since $m\le1+p^{-1}$, we obtain the lower bound in~\eqref{eq:Lp-global}.

For the upper bound, we use the following trick with powers. For every
$f\in\PW_1^p(\R)$ and $m\in\mathbb N$, the function
$g(t)=f(t/m)^m$ belongs to $\PW_1^{p/m}(\R)$.
Hence $\mathcal L_p^p\le m\mathcal L_{p/m}^{p/m}$.
By~\cite[Theorem~1.3]{BCOS}, we obtain
\begin{equation}\label{c0}
\mathcal L_p^p\le p\lim_{q\downarrow0}
\frac{\mathcal L_q^q}{q}=c_0p,
\end{equation}
where $0.181<c_0<0.183$ (our $c_0$ is the constant
in~\cite{BCOS} divided by $2\pi$).
On the other hand, the lower bound in~\eqref{eq:GorMar-Nikolskii}
for $N=2$ and~\cite[Theorem~2]{Instanes} give, for $p\ge1$,
\[
\mathcal L_p^p\le\frac{2^p}{\pi B_p}
\le\sqrt{\frac{p+1}{2\pi}},
\]
where the last inequality follows from~\eqref{eq:Bp}
and the logarithmic convexity of the gamma function.
Combining this bound for $p\ge4$ with~\eqref{c0} for $p\le4$,
we obtain~\eqref{eq:Lp-global}.

Put $x=Np/\sqrt{1+p}$. For $N\ge2$,
\eqref{eq:GorMar-Nikolskii} and~\eqref{eq:Lp-global} yield
\[
\mathcal N_{N,p}^p\ge
\lfloor N/2\rfloor\frac{p}{\sqrt{1+p}}\ge x/3.
\]
On the other hand, testing $(1+z)^N$ and using
$\cos u\le e^{-u^2/2}$ for $|u|\le\pi/2$, we obtain
\[
\mathcal N_{N,p}^p\ge
\Bigl(\frac1\pi\int_{-\pi/2}^{\pi/2}\cos^{Np}u\,du\Bigr)^{-1}
\ge\sqrt{\pi Np/2}.
\]
In particular, for $N=1$ we have $\mathcal N_{1,p}^p\ge x$.
Thus, for $x\ge12$,
\[
\mathcal N_{N,p}^p-1\ge \frac{x}3-1\ge \frac{x}4.
\]
For $1\le x\le12$, we have
\[
\mathcal N_{N,p}^p-1\ge\sqrt{
\frac{\pi x}2}-1\ge \frac{x}4.
\]
Finally, for $0<x<1$, using $Np\ge x$ and
$1-v^x\ge x(1-v)$ for $0\le v\le1$, we obtain
\[
\mathcal N_{N,p}^p-1
\ge\frac1\pi\int_{-\pi/2}^{\pi/2}(1-\cos^x u)\,du
\ge(1-2/\pi)x\ge x/4.
\]

For the upper bound, if $p\ge1$, the estimate
of~\cite[Theorem~2]{Instanes} gives
\[
\mathcal N_{N,p}^p-1\le N\sqrt{\pi(p+1)/2}
\le\frac{\pi Np}{\sqrt{1+p}}.
\]
If $0<p<1$ and $Np\ge1$, then $N\ge2$ and $\lceil p^{-1}\rceil\le N$.
By~\eqref{eq:GorMar-Nikolskii} and~\eqref{c0},
\[
\mathcal N_{N,p}^p-1\le\pi(3N+1)c_0p
\le\frac{\pi Np}{\sqrt{1+p}}.
\]
Finally, if $Np<1$, then $\mathcal N_{N,p}\le\mathcal N_{N,0}=2^N$,
whence
\[
\mathcal N_{N,p}^p-1\le2^{Np}-1\le Np
\le\frac{\pi Np}{\sqrt{1+p}}.
\]
This proves~\eqref{a-n-p}; the case $p=0$ follows by continuity.

(iii) For $0<p<\infty$, set $A_p=\mathcal N_{N,p}^p/(2\pi)$,
$b=1/(2\pi)$, and $\mathcal C_p(s)=\mc_{N,p}^{*}(s)$.
By~\eqref{a-n-p},
\begin{equation}\label{eq:Ap-bounds}
A_p=b+pa_{N,p}\le b+N\sqrt p/2,\quad A_pa_{N,p}=O(N^2).
\end{equation}
By the definition of $A_p$, we have $\mathcal C_p(s)\le A_ps$.

For $T(t)=P(e^{it})$, $0\ne P\in\mathcal P_N$, let
$M=|T(t_0)|=\|T\|_{\infty,\T}$. Bernstein's inequality applied
to $Q=|T|^2$ gives $\|Q''\|_{\infty,\T}\le N^2M^2$, and hence
\begin{equation}\label{eq:local-Bernstein}
|T(t_0+t)|^2\ge M^2(1-N^2t^2/2).
\end{equation}
Applying this estimate to an extremizer for the Nikol'skii problem
with $t_0=0$ and integrating over $I_s$, we obtain
$\mathcal C_p(s)\ge A_ps(1-N^2s^2/8)^{p/2}$.
Together with the upper bound and the inequality
$1-(1-x)^{p/2}\le px$ for $0\le x\le1/2$, this gives
\begin{equation}\label{eq:C-local}
\mathcal C_p(s)=A_ps+O(pA_pN^2s^3)
\end{equation}
uniformly over $N\ge1$ and $0<p<\infty$ as $Ns\to0$.

Suppose first that $A_ps\le1/2$. Since
$bs\le\mathcal C_p(s)\le A_ps$, by~\eqref{R-C-N} and~\eqref{eq:C-local},
we obtain
\begin{align}
\log\mathcal R_{N,p}^{*}(s)
&=\frac1p\int_{bs}^{\mathcal C_p(s)}\frac{du}{1-u}
=\frac{\mathcal C_p(s)-bs}{p}
+O\Bigl(\frac{A_p(A_p-b)}{p}\,s^2\Bigr)\notag\\
&=a_{N,p}s+O(A_pN^2s^3+A_pa_{N,p}s^2)
=a_{N,p}s+O((Ns)^2),
\label{eq:log-R-small}
\end{align}
where the last equality follows from~\eqref{eq:Ap-bounds}
and $A_ps\le1/2$.

Now suppose that $A_ps>1/2$. Since
$1/2<A_ps\le bs+Ns\sqrt p/2$ by~\eqref{eq:Ap-bounds},
we have $p^{-1}=O((Ns)^2)$ for sufficiently small $Ns$.
For any measurable set $E\subset\T$ with $|E|=s$, put
$F=\T\setminus E$. Since $|F\cap(t_0-s,t_0+s)|\ge s$,
by~\eqref{eq:local-Bernstein},
\[
\int_F|T|^p\,dt\ge sM^p(1-N^2s^2/2)^{p/2},\quad
\int_E|T|^p\,dt\le sM^p.
\]
Consequently,
\[
\bigl(\mathcal R_{N,p}^{*}(s)\bigr)^p
\le1+(1-N^2s^2/2)^{-p/2},
\]
and hence
\[
0\le\log\mathcal R_{N,p}^{*}(s)
\le-\frac12\log(1-N^2s^2/2)+\frac{\log2}{p}
=O((Ns)^2).
\]
Since $a_{N,p}s=O((Ns)^2)$ in this range by~\eqref{a-n-p},
we again obtain~\eqref{eq:log-R-small}.

Taking the exponential and using~\eqref{a-n-p}, we arrive at
\[
\mathcal R_{N,p}^{*}(s)=1+a_{N,p}s+O((Ns)^2)
\]
uniformly over $N\ge1$ and $0<p<\infty$ as $Ns\to0$.
The endpoint cases follow by continuity in $p$
(see Proposition~\ref{prop:infty-limit}).
\end{proof}

\subsection{The case $s\uparrow2\pi$}

\begin{proposition}\label{prop:R-near-full}
Let $N\ge1$ be fixed and $s\uparrow2\pi$. Then, uniformly over
$0\le p\le\infty$
\[
\mathcal R_{N,p}^{*}(s)=b_{N,p}(2\pi-s)^{-N}(1+o_N(1)),
\]
where $b_{N,p}$ for $0<p<\infty$ is defined in~\eqref{a-b-def}, and
\begin{equation}\label{eq:R-near-full-0infty}
b_{N,p}=
\begin{cases}
(2e)^N, & p=0,\\
8^N\,\frac{\Gamma(N/2+1/2)}{\sqrt\pi\,\Gamma(N/2+1)}, & p=1,\\
\bigl((2N+1)\binom{2N}{N}^{3}\bigr)^{1/2}, & p=2,\\
2^{3N-1}, & p=\infty.
\end{cases}
\end{equation}
\end{proposition}

\begin{proof}
Set $\varepsilon=2\pi-s$ and
$F_\varepsilon=[\pi-\varepsilon/2,\pi+\varepsilon/2]$. By
Theorem~\ref{thm:main} and Propositions~\ref{prop:saturation}
and~\ref{prop:geometry} (for $p=0,\,\infty$, see
Proposition~\ref{prop:add-L0} and~\eqref{P-T}),
a real representative of the extremal polynomial has the form
\[
q_\varepsilon(t)=A_\varepsilon
\prod_{j=1}^N2\sin\frac{t-\pi-\varepsilon x_{j,\varepsilon}/2}{2},
\quad x_{j,\varepsilon}\in[-1,1].
\]
Set $P_\varepsilon(x)=\prod_{j=1}^N(x-x_{j,\varepsilon})$.
For $t=\pi+\varepsilon x/2$, using $\sin y/y=1+O(y^2)$
as $y\to0$, we obtain
\[
\|q_\varepsilon\|_{p,F_\varepsilon}
=|A_\varepsilon|\Bigl(\frac{\varepsilon}{2}\Bigr)^N
\|P_\varepsilon\|_{p,[-1,1]}(1+O_N(\varepsilon^2))
\]
uniformly over $0\le p\le\infty$ and all $x_{j,\varepsilon}\in[-1,1]$.

On the other hand, put
\[
W_\varepsilon(t)=q_\varepsilon(t)/A_\varepsilon,\quad
W_0(t)=(-2\cos(t/2))^N.
\]
The coefficients of $e^{iNt/2}W_\varepsilon(t)$ as a polynomial
in $e^{it}$ converge to those of $e^{iNt/2}W_0(t)$ uniformly
over the positions of the zeros. Hence, by the joint continuity
proved in Subsection~\ref{sec:infty},
\[
\|W_\varepsilon\|_{p,\T}
=\|W_0\|_{p,\T}(1+o_N(1))
\]
uniformly over $0\le p\le\infty$ and all $x_{j,\varepsilon}\in[-1,1]$.
Maximizing the ratio
$\|q_\varepsilon\|_{p,\T}/\|q_\varepsilon\|_{p,F_\varepsilon}$
over $x_{j,\varepsilon}\in[-1,1]$, we obtain
\[
\varepsilon^N\mathcal R_{N,p}^*(s)
=\frac{2^N\|W_0\|_{p,\T}}{m_{N,p}}\,(1+o_N(1)),
\]
since projecting the zeros of a monic polynomial onto $[-1,1]$
cannot increase its norm on this interval.

For $p=0,\,1,\,2,\,\infty$, the extremal monic polynomials are,
respectively,
$$x^N,\quad 2^{-N}\mathrm U_N(x),\quad
2^N\binom{2N}{N}^{-1}\mathrm L_N(x),\quad
2^{1-N}\mathrm T_N(x),$$
where $\mathrm U_N$ is the Chebyshev polynomial of the second kind
and $\mathrm L_N$ is the Legendre polynomial
(see~\cite{KS88,Rokina23} and, for $p=0$,~\cite{Glazyrina05}).
Hence,
\[
m_{N,0}=e^{-N},\quad
m_{N,1}=2^{-N},\quad
m_{N,2}=\frac{2^N}{\sqrt{2N+1}\,\binom{2N}{N}},\quad
m_{N,\infty}=2^{1-N}.
\]
Together with $\|W_0\|_{0,\T}=1$ and
$\|W_0\|_{\infty,\T}=2^N$, these give~\eqref{eq:R-near-full-0infty}.

Finally, since $m_{N,p}\ge m_{N,0}=e^{-N}$, the coefficients
$b_{N,p}$ are bounded uniformly in $p$. Thus $b_{N,p}$ is the
uniform limit of the continuous functions
$\varepsilon^N\mathcal R_{N,p}^*(2\pi-\varepsilon)$
(see Proposition~\ref{prop:infty-limit}) and hence is continuous
on $[0,\infty]$.
\end{proof}

\section{Final remarks}\label{sec:final-remarks}

We conclude with two applications of the polynomial results, one to
bandlimited functions and the other to $L^1$ concentration on the circle.
In view of their length, the proofs will be given in a separate paper.

\subsection{Bandlimited functions}
As $N\to\infty$ and $Ns/2\to\sigma>0$, the Remez
problem for algebraic polynomials of degree at most $N$ on the circle naturally
passes to the corresponding problem for the Paley--Wiener space $\PW_\tau^p(\R)$ of entire
functions of exponential type at most $\tau>0$ such that
$\|f\|_{L^{p}(\R)}<\infty$.
By scaling, it suffices to consider
the case $\tau=1$.

For a measurable set $E\subset\R$, $0<p\le\infty$, and $\sigma\ge 0$, put
\[
\mathcal R_{p}(E) =\sup_{0\ne f\in\PW_1^p(\R)}
\frac{\|f\|_{L^p(\R)}}{\|f\|_{L^p(\R\setminus E)}}, \quad \mathcal R_{p}^{*}(\sigma)
=\sup_{E\subset\R,\; |E|=\sigma}\mathcal R_{p}(E).
\]
For $0<p<\infty$, also define the concentration
\[
\mc_{p}(E) =\sup_{0\ne f\in\PW_1^p(\R)}
\frac{\int_E|f(x)|^p\,dx}{\int_\R|f(x)|^p\,dx}, \quad \mc_{p}^{*}(\sigma)
=\sup_{E\subset\R,\; |E|=\sigma}\mc_{p}(E).
\]
We have
\begin{equation*}
\mathcal R_{p}^{*}(\sigma) =\bigl(1-\mc_{p}^{*}(\sigma)\bigr)^{-1/p}.
\end{equation*}
As in the case of $\T$, we identify extremal pairs up to the transformation
\[
(f,E)\mapsto (cf(\Cdot-h),E+h),
\quad 0\ne c\in\mathbb C,\quad h\in\R.
\]
In what follows, unless otherwise stated, we take the interval centered at zero:
\[
J_\sigma:=(-\sigma/2,\sigma/2)\subset\R.
\]

The following theorem is our main result in this direction.

\begin{theorem}\label{thm:PW}
Let $0<p<\infty$, $\sigma>0$, and let $(\sigma_N)$ be a sequence
of positive numbers converging~to~$\sigma$.

\begin{enumerate}[\rm (i)]
\item We have
\begin{equation}\label{eq:PW-Remez}
\mathcal R_p^*(\sigma)=\mathcal R_p(J_\sigma)
=\lim_{N\to\infty}\mathcal R_{N,p}^{*}(2\sigma_N/N).
\end{equation}

\item The extremal pair $(f_\sigma,J_\sigma)$ is unique.
The extremizer $f_\sigma$, normalized by $f_\sigma(0)=1$,
is even and has only simple real zeros.
Moreover, $f_\sigma$ is positive and strictly decreasing on
$[0,\sigma/2]$, and $|f_\sigma(t)|\le f_\sigma(\sigma/2)$
for $|t|\ge\sigma/2$.

\item If $P_N\in\mathcal P_N$ are extremizers for
$\mathcal R_{N,p}(I_{2\sigma_N/N})$, normalized by $P_N(1)=1$, then
$e^{-iz}P_N(e^{2iz/N})$ converges locally uniformly in $\C$ to $f_\sigma$
 and
\begin{equation*}
\|e^{-i\Cdot}P_N(e^{2i\Cdot/N})-f_\sigma\|_{L^p(J_{\pi N})}\to0,
\quad N\to\infty.
\end{equation*}
\end{enumerate}
\end{theorem}

\begin{theoremPWprime}
Let $0<p<\infty$, $\sigma>0$, and let $(\sigma_N)$ be a sequence
of positive numbers converging~to~$\sigma$. We have
\begin{equation}\label{eq:PW-limit}
\mc_p^*(\sigma)=\mc_p(J_\sigma)=\lim_{N\to\infty}\mc_{N,p}(I_{2\sigma_N/N}).
\end{equation}
Assertions (ii) and (iii)
of Theorem~\ref{thm:PW} hold with
$\mathcal R_{N,p}(I_{2\sigma_N/N})$ replaced by
$\mc_{N,p}(I_{2\sigma_N/N})$.
\end{theoremPWprime}

 The case $p=\infty$ admits an explicit solution and requires
a different approach to uniqueness. We retain the notation
of Theorem~\ref{thm:PW}.

\begin{proposition}
For $p=\infty$, equality~\eqref{eq:PW-Remez} holds,
 and the extremal pair $(f_\sigma,J_\sigma)$ is unique.
The Remez constant and the extremizer are given by
\begin{equation*}
\mathcal R_\infty^*(\sigma)=\cosh(\sigma/2),\quad
f_\sigma(z)=\frac{\cos\sqrt{z^2-\sigma^2/4}}{\cosh(\sigma/2)}.
\end{equation*}
Moreover, recalling~\eqref{P-T}, set
\[
q_N(t)=\frac{\mathrm T_N(\sec(\sigma_N/(2N))\cos(t/2))}
{\mathrm T_N(\sec(\sigma_N/(2N)))},\quad q_N(0)=1.
\]
Then $q_N(2\Cdot/N)$ converges locally uniformly
in $\C$ to $f_\sigma$, and
\begin{equation*}
\|q_N(2\Cdot/N)-f_\sigma\|_{L^\infty(J_{\pi N})}\to0,
\quad N\to\infty.
\end{equation*}
\end{proposition}

\subsubsection{Historical remarks}
Let $0<\gamma\le 1$ and $a>0$. A measurable set $F\subset\R$ is called \emph{$(\gamma,a)$-relatively dense}
if $|F\cap(x+J_a)|\ge\gamma a$ for all $x\in\R$.
The Logvinenko--Sereda theorem~\cite{LS}
states that for $1\le p<\infty$ the inequality
$\|f\|_{L^p(\R)}\le C\|f\|_{L^p(F)}$
holds 
for all $f\in\PW_1^p(\R)$
with some constant $C>0$ independent of $f$ if and only if
$F$ is relatively dense.
For $p=\infty$,
relative density remains sufficient but is no longer necessary.
If $|E|=\sigma$, then $F=\R\setminus E$ is
$(1-\sigma/a,a)$-relatively dense for every $a>\sigma$, and these parameters cannot be improved
uniformly over such $E$. The quantitative form of the
Logvinenko--Sereda theorem was obtained by Kovrijkine~\cite{Kovrijkine}.
His results imply that
\begin{equation}\label{kovr}
\mathcal R_p^{*}(\sigma)\le e^{C\sigma+O(1)},\quad
\sigma\to\infty,\quad 1\le p\le\infty,
\end{equation}
where one can take $C=587$.

For $p=1$, Donoho and Logan~\cite{DL92} and Husain and
Littmann~\cite{HL} obtained estimates of the form
\[
\mc_1(E)\le C_a\sup_{x\in\R}|E\cap(x+J_a)|,
\]
where $C_a$ is independent of $E$.
Lemma~3 of Donoho and Stark~\cite{DS89} implies
\begin{equation}\label{C1-tau-pi}
\mc_{1}^{*}(\sigma)\le \frac{\sigma}{\pi}.
\end{equation}
By means of Levitan polynomials and their trigonometric result~\eqref{C-R-L1},
Malykhin and Ryutin~\cite{MR} established
\[
\mc_{1}^{*}(\pi)=\mc_{1}(J_\pi)=\frac12
\]
with an extremizer $\cos(z)/(1-4z^2/\pi^2)$. For $p=2$, the formula
\[
\mc_2^*(\sigma)=\mc_2(J_\sigma),\qquad \sigma>0,
\]
is a well-known conjecture of Donoho and Stark~\cite{DS89}, which was
proved by Abreu and Speckbacher~\cite{AS}.
Zelent~\cite{Zelent} stated, without proof,
that intervals are the only extremal sets.
Slepian and Pollak~\cite[Section~4.3]{SlepianPollak} showed that $\mc_2(J_\sigma)$ equals
the largest eigenvalue of a truncated convolution operator on $L^2([-1,1])$
with kernel $\sin(\sigma x/2)/(\pi x)$, and that an extremizer is the first prolate
spheroidal wave function.

\subsubsection{Paley--Wiener spaces}
Following \cite{DaiGorTik20},
 we define the Nikol'skii constant for $\PW_1^p(\R)$ by
\begin{equation}\label{Lp-const-def}
\mathcal L_p=\sup_{0\ne f\in\PW_1^p(\R)}
\frac{\|f\|_{L^\infty(\R)}}{\|f\|_{L^p(\R)}}.
\end{equation}
For $0<p<\infty$, by~\eqref{eq:GorMar-Nikolskii},
$\mathcal N_{N,p}^p=\pi N\mathcal L_p^p(1+O_p(N^{-1}))$ as $N\to\infty$.

The definition of $\mathcal L_p$ immediately gives
\begin{equation}\label{C-L-bound}
\mc_p^*(\sigma)\le\sigma\mathcal L_p^p,\quad 0<p<\infty.
\end{equation}
For $p=1$, this improves the bound of Donoho and Stark~\eqref{C1-tau-pi},
since $\pi\mathcal L_1=0.54092\ldots$.
It is important to mention that using the method of the recent paper~\cite{BORS}, one can compute $\mathcal L_1$ to arbitrary precision.
The next result shows that the bound in~\eqref{C-L-bound} is asymptotically sharp.

\begin{corollary}
For every $0<p<\infty$, as $\sigma\downarrow0$,
\[
\mc_p^*(\sigma)=\mathcal L_p^p\sigma+O_p(\sigma^3)\quad\text{and}\quad
\mathcal R_p^*(\sigma)=1+\frac{\mathcal L_p^p}{p}\,\sigma+O_p(\sigma^2).
\]
\end{corollary}

The next proposition gives a sharp asymptotic refinement
of Kovrijkine's bound~\eqref{kovr}.

\begin{proposition}
Let $0<p\le\infty$. As $\sigma\to\infty$, we have
\begin{equation*}
\mathcal R_p^*(\sigma)\sim e^{\sigma/2}
\begin{cases}
B_p^{-1/p}(\pi p\sigma)^{-1/(2p)}, & 0<p<\infty,\\
1/2, & p=\infty.
\end{cases}
\end{equation*}

Moreover, for the extremizer $f_\sigma$ normalized by
$f_\sigma(0)=1$, we have
\begin{equation*}
f_\sigma(\sqrt{\sigma/2}\,z)\to e^{-z^2/2}
\quad\text{locally uniformly in $\C$ and in $L^p(\R)$}.
\end{equation*}
\end{proposition}

\subsection{$L^{1}$ concentration}
For $N\ge0$ and $k>1$, let $s_{N,k}$ be the unique solution of
\[
\mc_{N,1}(I_s)=\frac1k,\quad 0<s<2\pi.
\]
Note that $0<s_{N,k}<2\pi/k$ for $N\ge1$, while
$s_{0,k}=2\pi/k$.

As an application of Theorem~\ref{thm:main}, we present a method
for computing $s_{N,k}$. Set
\[
g_N=\mathbf1_{I_\theta}+(-1)^N\mathbf1_{I_\theta+\pi},\quad
0<\theta<\pi.
\]
The key observation is that
\begin{equation*}
\mc_{N,1}(I_{2\theta})=\sup_{0\ne T\in\mathcal T_N^{\R}}
\frac{\int_\T g_N(t)T(t)\,dt}{\int_\T|T(t)|\,dt}.
\end{equation*}

Thus, the concentration problem reduces to minimizing
the $L^1$ norm $\int_\T|T|\,dt$ subject to the linear constraint
$\int_\T g_NT\,dt=1$.
Following Geronimus~\cite[Theorem~I]{Ger38}, we obtain the following
criterion. Let $N=2n+\delta$, $\delta\in\{0,1\}$, and
$V_{N,k}(\theta)=(\mu_{i-j}(\theta))_{i,j=0}^n$,
where the entries are determined by the Taylor expansion
\[
\tan\biggl(k\sum_{j=0}^\infty
\frac{\sin((2j+\delta)\theta/2)}{2j+\delta}\,z^{2j+\delta}\biggr)
=z^\delta\sum_{j=0}^\infty\mu_j(\theta)z^{2j},\quad
\mu_j(\theta)=0,\quad j<0,
\]
where the quotient is taken to be $\theta/4$ if $2j+\delta=0$.

\begin{proposition}
Let $N\ge0$ and $k>1$. Then $s_{N,k}/2$ is the smallest
$\theta\in(0,\pi/k]$ for which the system
\[
V_{N,k}(\theta)(b_0,\ldots,b_n)^T=(b_n,\ldots,b_0)^T
\]
has a nonzero real solution.
For this $\theta$, the solution is unique up to a constant factor,
and
\[
q(t)=\Re\bigl(e^{-iNt/2}b(e^{it})^2\bigr),\quad
b(z)=\sum_{j=0}^n b_jz^j,
\]
is a real representative of an extremal polynomial
for $\mc_{N,1}(I_{2\theta})$.
\end{proposition}

For integer $k$, the degree and the concentration level can be
interchanged as follows.

\begin{theorem}
For all integers $N\ge0$ and $k\ge2$,
\begin{equation*}
s_{N,k}=s_{k-2,N+2}.
\end{equation*}
Moreover,
\begin{equation*}
\mc_1^*\Bigl(\frac{\pi}{\mathcal N_{k-2,1}}\Bigr)=\frac1k.
\end{equation*}
\end{theorem}

For $s=s_{N,k}=s_{k-2,N+2}$, the extremal polynomials for
$\mc_{N,1}(I_s)$ and $\mc_{k-2,1}(I_s)$ can be expressed
explicitly in terms of a single homogeneous polynomial
of degree ${\lfloor\min\{N,k-2\}/2\rfloor}$ in two variables.
This degree remains bounded as $N\to\infty$ for fixed $k$
and vice versa.
In particular, since $s_{0,k}=2\pi/k$, we obtain
\begin{equation*}
s_{N,2}=s_{0,N+2}=\frac{2\pi}{N+2},\quad N\ge0.
\end{equation*}
For $N=2n$, this recovers~\eqref{C-R-L1} for all $n\ge1$,
with the Rogosinski polynomial as an extremizer
(see also~\cite{Areshidze}).

As further examples, we give explicit formulas for $k=3,\,4,\,5$.
Set $\ell=N+2$ for brevity. Then
\begin{equation}\label{eq:ger-examples}
\begin{aligned}
s_{N,3}&=4\arcsin\frac1\ell,\\
s_{N,4}&=2\theta_\ell,\quad
\cos\frac{\ell\theta_\ell}2=\frac\ell2\sin\theta_\ell,\quad
0<\theta_\ell<\frac\pi\ell,\\
s_{N,5}&=4\arcsin\frac{t_\ell}\ell,\quad
(1+t_\ell)^3-\frac{4t_\ell^3}{\ell^2}=4,\quad
0<t_\ell<1.
\end{aligned}
\end{equation}
For example, when $k=3$, an extremal real representative is
$\mathrm U_{N+1}'\bigl(\frac{\cos(t/2)}{\sqrt{1-1/\ell^2}}\bigr)$,
where $\mathrm U_N$ is the Chebyshev polynomial of the second kind.

By~\eqref{eq:ger-examples} and~\eqref{eq:PW-limit}, we obtain
$\mc_1(J_{\sigma_k})=1/k$, $k=3,\,4,\,5$,
where $\sigma_3=2$, $\sigma_4=2\rho$, and
$\sigma_5=2(\sqrt[3]{4}-1)$, with $\rho\in(0,\pi/2)$
being the root of $\cos\rho=\rho$.
In particular, for $k=3$, an extremizer is given by
$\frac{\sin\sqrt{z^2-1}-\sqrt{z^2-1}\,\cos\sqrt{z^2-1}}
{(z^2-1)^{3/2}}$.

\subsection*{Use of artificial intelligence}
This work was initiated as a natural continuation of~\cite{NT,TY}.
The authors formulated the problems and developed the general approach
based on the methods of~\cite{AS,Erdelyi-Remez,TY}.
Large language models were used to develop technical details and
explore mathematical arguments. The main results were obtained in September 2026
and since then the authors have worked on the presentation of the results.
In the present version all the proofs generated by AI were revised and rewritten.
The authors 
 take full responsibility for the content of the paper.

\end{document}